\documentclass[11pt,a4paper]{article}
\usepackage[T1]{fontenc}
\usepackage{lmodern}
\usepackage{amsmath,amssymb,amsthm,mathtools}
\usepackage[margin=26mm,top=25.5mm,bottom=26mm,headheight=14.5pt]{geometry}
\usepackage{enumitem,microtype,fancyhdr}
\usepackage{xcolor}
\definecolor{linkblue}{HTML}{135C74}
\usepackage{hyperref}
\hypersetup{colorlinks=true,linkcolor=linkblue,citecolor=linkblue,urlcolor=linkblue,
pdftitle={The Soria and Zygmund Conjectures for Rectangular Maximal Operators},
pdfsubject={Sharp differentiation for Cordoba-type bases and endpoints for monotone supports}}
\setlist{itemsep=2pt,topsep=4pt,parsep=1pt}
\setlist[enumerate]{leftmargin=*,label=(\roman*)}
\setlist[itemize]{leftmargin=1.6em}
\numberwithin{equation}{section}
\newtheorem{theorem}{Theorem}[section]
\newtheorem{proposition}[theorem]{Proposition}
\newtheorem{lemma}[theorem]{Lemma}
\newtheorem{corollary}[theorem]{Corollary}
\newtheorem{conjecture}[theorem]{Conjecture}
\theoremstyle{definition}

\theoremstyle{remark}

\newcommand{\R}{\mathbb{R}}
\newcommand{\N}{\mathbb{N}}
\newcommand{\ind}{\mathbf{1}}
\DeclareMathOperator{\diam}{diam}
\DeclareMathOperator{\sgn}{sgn}
\newcommand{\cD}{\mathcal{D}}

\theoremstyle{plain}
\newtheorem{main}{Theorem}

\newcommand{\upperav}[2]{\overline D_{#1} #2}
\newcommand{\lplus}{\log^{+}}
\newcommand{\avgR}[2]{\frac{1}{|#1|}\int_{#1} #2}
\newcommand{\bS}{\textup{\textbf{S}}}
\newcommand{\bZ}{\textup{\textbf{Z}}}
\newcommand{\base}{\mathcal B}
\newcommand{\litdoi}[1]{\href{https://doi.org/#1}{\nolinkurl{#1}}}
\newcommand{\litpre}[1]{\href{https://arxiv.org/abs/#1}{\mbox{arXiv:#1}}}
\begin{document}
\setlength{\abovedisplayskip}{9pt plus 2pt minus 4pt}
\setlength{\belowdisplayskip}{9pt plus 2pt minus 4pt}
\thispagestyle{plain}
\begin{center}
{\LARGE\bfseries The Soria and Zygmund Conjectures for\\[3pt]
Rectangular Maximal Operators\par}
\vspace{6pt}
{\large Jiecheng Chen, Dashan Fan, Fengyou Sun, Junyan Zhao\par}
\vspace{6pt}
{\small 28 December 2026}
\end{center}

\begin{abstract}
We introduce the permutation dimension $r$ of a class of rectangular
bases and conjecture a uniform weak $L(\log L)^{r-1}$ bound for its
maximal operators. This includes the pairwise-sign form of Soria's
conjecture and corrects Zygmund's original prediction. We prove
that the uniform exponent cannot be lowered.
For each pattern of monotone dependence on freely varying parameters,
one real-analytic system attains the optimal weak-type constants of the
class at every diameter cutoff. We prove the bound for all such
patterns with $r\le3$.

For C\'ordoba-type bases in $\R^n$ with $2\le k<n$ free sides,
$r=n-1$ and the upper bound follows from Martikainen's
estimate for one dependent side.
Let $\gamma:[0,\infty)\to[0,\infty)$ be strictly increasing with
$\gamma(0)=\gamma(0+)=0$ and $\liminf_{t\to\infty}\gamma(t)/t>0$.
We prove that all these bases differentiate $\gamma(L)$ if and only if
\[
 \liminf_{t\to\infty}\frac{\gamma(t)}{t(\log t)^{n-2}}>0.
\]
Thus $k-1$ logarithms do not suffice for $n/2<k\le n-2$, answering
Oniani's question in this range. For each $(n,k)$, one analytic basis
gives infinite upper averages everywhere on the open unit cube for a
suitable rearrangement of $|f|$ whenever $f\in L^1\setminus L(\log L)^{n-2}$
on that cube.

For freely varying parameters we reduce the first open case $r=4$
to a single eight-dimensional weak $L(\log L)^3$ estimate.
\end{abstract}

{\small
\par}

\section{Introduction}\label{sec:intro}
How many logarithms are needed in a weak estimate for a rectangular
maximal operator? In four dimensions $(s,t,st,st^2)$ requires one
logarithm \cite{mart,multi,two}. Allowing arbitrary nondecreasing
functions of $s,t$ in the last two positions raises the sharp uniform
power to two \cite{cordoba,mart,rey,soria}. We count the side lengths
whose orders can be prescribed independently. This count depends on
the allowed comparisons and dependencies. It predicts the exponent
for the class, which may exceed that of an individual family.

For a nonempty set $\Lambda\subset(0,\infty)^n$, let $\base_\Lambda$ consist of all
translates of open axis-parallel rectangles with side vector $\ell(Q)\in\Lambda$.
Write
\[
 M_\Lambda f(x)=\sup_{x\in Q\in\base_\Lambda}\avgR{Q}{|f|},
 \qquad \Phi_p(t)=t(1+\lplus t)^p\quad(t>0),\qquad \Phi_p(0)=0 .
\]
Here $p\ge0$ is the logarithmic exponent. We write $W_p$ for the inequality
\begin{equation}\label{eq:weak}
 |\{M_\Lambda f>\lambda\}|\le C\int_{\R^n}\Phi_p(|f|/\lambda)
 \qquad(\lambda>0)
\end{equation}
for all measurable $f$, and $C_p(\Lambda)$ for its best constant, possibly infinite.
Write $M_{\Lambda,\rho}$ for the restriction to rectangles of diameter $<\rho$.
Strict superlevel sets are open, even for uncountable $\Lambda$. For locally
integrable inputs, closed rectangles give the same truncated maximal
functions and differentiation limits. Indeed, translate a closed rectangle
through $x$ by arbitrarily small vectors that put $x$ in its interior.
Its diameter is unchanged and its averages converge to the original
average by local integrability. The reverse comparison follows by taking
closures.

\subsection{Permutation dimension and the common conjecture}
Jessen, Marcinkiewicz and Zygmund \cite{jmz} proved that arbitrary
rectangles in $\R^n$ differentiate $L(\log L)^{n-1}$, and Saks
\cite{saks} proved sharpness. Zygmund \cite{zyg} showed that $k-1$
logarithms suffice if the side lengths take at most $k$ distinct
values. Soria \cite{soria} disproved the broader conjecture that
monotonicity in $k$ parameters alone suffices. His monomial problem
concerns side lengths $s^{a_i}t^{b_i}$ with nonnegative exponents.
For real exponents see Sun, Chen, Fan and Zhao
\cite[Theorem~1.1]{multi}. In positive rank, choosing a basis of
exponent rows gives the form in Martikainen \cite[Theorem~8.10]{mart}.
Throughout, \cite{mart} refers to version~4.

\paragraph{Monotone dependence.}
Write $[h]=\{1,\ldots,h\}$. A \emph{support list} $H=(S_1,\ldots,S_n)$ consists of
nonempty subsets of $[h]$, with repetitions allowed. Set
\[
 \Lambda_H(\varphi)=
 \{(\varphi_i(x_{S_i}))_{i=1}^n:x\in(0,\infty)^h\},
\]
where each $\varphi_i$ is positive and coordinatewise nondecreasing.
It may ignore arguments. An identity side with $S_i=\{v\}$ is a \emph{display}
of $x_v$. Some or all parameters may have no display.

\paragraph{Affine comparisons.}
Let $P=(p_1,\ldots,p_h)$ affinely span $\R^{d-1}$.
Call a nonempty $X\subset(0,\infty)^h$ \emph{admissible for $P$} if for every $x,x'\in X$
there is an affine function $L$, allowed to depend on the pair, such that
\[
 (x'_v-x_v)L(p_v)>0\qquad\text{whenever }x'_v\ne x_v .
\]
A tie imposes no condition. For example, let $\log X\subset w+V$,
where $\dim V=d$ and $u\in V$ is strictly positive. The functionals
$p_v:z\mapsto z_v/u_v$ on $V$ affinely span the hyperplane
$\{p\in V^*:p(u)=1\}$. Evaluation at $\log x'-\log x$ gives the required $L$.

For joint data $(P,H)$ consider the family
\begin{equation}\label{eq:joint}
 \Lambda=\{(\varphi_i(x_{S_i}))_{i=1}^n:x\in X\},\qquad
                   X\text{ admissible for }P.
\end{equation}
Call $I\subseteq[n]$ \emph{universal} if for each $m\ge1$ and each choice
of permutations $\pi_i$ of $[m]$, $i\in I$, there are common sites
$x^1,\ldots,x^m$ in an admissible $X$ and allowed maps such that
\[
 \varphi_i(x^a_{S_i})<\varphi_i(x^b_{S_i})
       \quad\Longleftrightarrow\quad \pi_i(a)<\pi_i(b)
       \qquad(a,b\in[m],\ i\in I).
\]
The set $X$, the sites and the maps may depend on the prescribed orders.
The \emph{permutation dimension} $r(P,H)$ is the largest size of a
universal set for the fixed data $(P,H)$.

\begin{conjecture}[Common endpoint]\label{conj:joint}
Every family in \eqref{eq:joint} satisfies $W_{r(P,H)-1}$ with constant $C_{h,n}$.
\end{conjecture}

\paragraph{Relation to Soria's conjecture.}
Take $n=h$ and $S_i=\{i\}$. Then $r(P,H)=d$ by
Theorem~\ref{thm:signed}. In this case Conjecture~\ref{conj:joint}
is equivalent to the pairwise-sign Soria conjecture $\bS$ of
\cite[Conjecture~4.1]{multi}, which asserts $W_{d-1}$ for every
admissible $X$ with constant $C_n$. Indeed, identity maps give $X$
itself, and nondecreasing singleton maps preserve admissibility.
For Soria's monomials $s^{a_i}t^{b_i}$ with $a_i+b_i>0$, take
$p_i=b_i/(a_i+b_i)$. The normalized logarithms
$(1-p_i)\log s+p_i\log t$ are affine in $p_i$. Thus $\bS$ predicts
$W_1$ for a rank-two exponent matrix.

\paragraph{Relation to Zygmund's original conjecture.}
The original prediction was differentiation of $L(\log L)^{h-1}$
whenever the sides are nondecreasing in $h$ parameters and can
shrink to zero \cite[Section~2]{oniani}. For affinely independent $p_v$, every $X$
is admissible, so it suffices to take the full orthant. Writing
$R(H)=r(P,H)$, we obtain from Conjecture~\ref{conj:joint} the
support-dependent correction $\bZ$, namely
$C_{R(H)-1}(\Lambda_H(\varphi))\le C_n$ (see Section~\ref{sec:signed}).
The exponents agree when all supports are singletons and every
parameter occurs. For the supports of Soria's counterexample
$(s,F(s,t),G(s,t))$ \cite{soria}, $h=2$ but $R(H)=3$. On finite sets with $s$ increasing and $t$
decreasing, we can prescribe the orders of $F$ and $G$ independently.
Thus $\bZ$ predicts two logarithms where Soria proved that one
does not suffice. Write $\bZ_{\le r}$ for $\bZ$ on lists with
$R(H)\le r$, each with its own exponent.

\paragraph{Necessity.}
Fix $(P,H)$ with $r=r(P,H)>1$. For $0\le p<r-1$,
Theorem~\ref{thm:necessary-power} bounds the uniform $W_p$ constant
from below by $c_{h,n,p}N^{1-p/(r-1)}$ even on finite tests with at
most $N$ positive monomials per nondisplay side.

\subsection{Exact constants and sharp bounds for monotone supports}
Following Oniani \cite{oniani}, we denote by $\Gamma$ the class of
strictly increasing functions
$\gamma:[0,\infty)\to[0,\infty)$ with $\gamma(0)=\gamma(0+)=0$ and
$\liminf_{t\to\infty}\gamma(t)/t>0$. Put
$\gamma(L)=\{f\text{ measurable}:\int_{\R^n}\gamma(|f|)<\infty\}$. The growth assumption gives $\gamma(L)\subset
L^1_{\mathrm{loc}}$. We use $L(\log L)^p$ for $\Phi_p(L)$, and
the same notation on a domain when the integral is restricted to it.
No convexity, continuity away from zero or doubling condition is imposed on $\gamma$.

Write $\Lambda^{<\rho}=\{\ell\in\Lambda:\|\ell\|_2<\rho\}$, and let
$C[\gamma;\Lambda]$ denote the best constant in \eqref{eq:weak} with
$\gamma$ in place of $\Phi_p$, with no constant inside $\gamma$.
This convention matters when $\gamma$ is not doubling.

\pdfbookmark[3]{Theorem A - Exact realization at every scale}{main-bookmark-A}
\begin{main}[Exact realization at every scale]\label{main:A}
Fix $H$ and designate any identity displays, at most one per parameter.
There is a single system $\psi$ respecting these displays. Each remaining
side is bounded and real analytic on its open positive orthant, with strictly
positive first partial derivatives and a smooth zero extension flat at the
boundary. Simultaneously for every $\rho>0$ and $p\ge0$,
\[
 C_p\big(\Lambda_H(\psi)^{<\rho}\big)
     =\sup_\varphi C_p\big(\Lambda_H(\varphi)\big).
\]
The supremum allows all positive coordinatewise nondecreasing maps on
the indicated supports, including arbitrary maps of this kind in the
designated columns. The same equality holds for $C[\gamma;\cdot]$
for every $\gamma\in\Gamma$, with infinite values allowed.
\end{main}

The system $\psi$ is independent of the cutoff, the gauge and the family under test. Rey
\cite[Lemma~1.1]{rey} encoded prescribed values along an antichain,
and Oniani \cite[Lemma~4.2 and Section~5]{oniani} placed finite grids
at successively smaller scales. Here Lemma~\ref{lem:embedding} realizes
every finite monotone table to arbitrary relative precision, using
one diagonal change of variables for all its rows. The Jacobian cancels
and the level $\lambda$ is unchanged. This gives equality even for
nondoubling gauges. The same argument applies to strong norms and
Tauberian constants (Section~\ref{sec:exact}).

A differentiation basis here contains arbitrarily small rectangles.
It differentiates a class if, for each $f$ in the class, the averages
over rectangles containing $x$ tend to $f(x)$ almost everywhere as
their diameters tend to zero. For $G=(0,1)^n$ and $u\in L^1_{\rm loc}$ put
\[
 \upperav{\Lambda}{u}(x)=
 \limsup_{\substack{x\in Q\in\base_\Lambda\\\diam Q\to0}}\avgR{Q}{u}.
\]
Functions on $G$ are extended by zero. By a rearrangement we mean composition
with a measure-preserving bijection $\omega$ of $\R^n$ equal to the identity
off $G$, with measurable inverse.

\pdfbookmark[3]{Theorem B - Monotone supports}{main-bookmark-B}
\begin{main}[Monotone supports]\label{main:B}
Fix $H$ and put $r=R(H)$.
\begin{enumerate}
\item If $r\ge2$, the system $\psi$ constructed in Theorem~\ref{main:A}
has the following property. For each
$f\in L^1(G)\setminus L(\log L)^{r-1}(G)$ there is a rearrangement with
\[
 \upperav{\Lambda_H(\psi)}{(|f|\circ\omega)}(x)=+\infty
 \qquad \text{for every }x\in G.
\]
In particular $r-1$ logarithms are necessary even at arbitrarily small
diameters.
\item If $r\le3$, then $C_{r-1}(\Lambda_H(\varphi))\le C_n$ for every
system of nondecreasing maps on $H$. Thus $\bZ_{\le3}$ holds.
\end{enumerate}
\end{main}

For (i) we verify Oniani's resonance hypothesis \cite{resonance}.
Theorem~\ref{thm:halo} bounds both the size of a level set and the
density of its test set inside a common small box.

The main step in (ii) is a uniform $W_2$ estimate for the triangle
\[
 (x,y,z,P(x,y),Q(x,z),L(y,z))
\]
with arbitrary positive nondecreasing $P,Q,L$.
The monomial case $(x,y,z,xy,xz,yz)$ follows from
\cite[Theorem~8.9]{mart} and \cite[Section~2.1]{multi}.
For the general triangle, \cite[Corollary~8.6]{mart} gives the strong
$L^p$ bound $O((p')^3)$, where $p'=p/(p-1)$. To obtain $W_2$ we
group the shapes just before each dyadic split. Lemma~\ref{lem:pre-section}
passes from uniform $W_1$ on these sections to $W_2$ on the family.
Each section admits its own ordering with at most one sign change,
so \cite[Theorem~1.3]{two} or \cite[Corollary~8.8]{mart} applies.

\paragraph{Limits of finite covers.}
By Theorems~\ref{main:A} and~\ref{main:B}, one analytic triangle
attains the optimal finite $W_2$ constant at every cutoff.
Proposition~\ref{prop:separation} rules out a finite cover, even up
to fixed factors, by the families of \cite[Corollary~8.7]{mart}
with power two and \cite[Theorem~8.9]{mart} with three free sides.
The obstruction persists if we also allow
\[
 \big(f_i(\beta_i\cdot t)\big)_{i=1}^6,\qquad
 t\in E\subseteq\R^3,\quad \beta_i\in\R^3,
\]
with fixed vectors and positive nondecreasing $f_i$. All three
parameters may be hidden. This includes the three-parameter models
of \cite[Lemma~7.7]{mart} without requiring a common direction.

For every cutoff, fixed factor $K\ge1$ and integer $m\ge1$, we give
$27^m$ vectors of which any one comparison family covers at most $26^m$.
Even a mixed cover requires at least $(27/26)^m$ families. This leaves
open other choices of paths in \cite[Theorem~7.1]{mart}.

\subsection{C\'ordoba-type bases and Oniani's question}
Soria \cite{soria} asked whether Zygmund's original conjecture holds
when all $k$ parameters occur as sides. For $2\le k<n$ consider the
\emph{C\'ordoba-type} family
\[
 \Lambda_\psi=\big\{(t_1,\ldots,t_k,\psi_1(t),\ldots,\psi_{n-k}(t)):
                       t\in(0,\infty)^k\big\}.
\]
Each $\psi_j$ is positive, coordinatewise nondecreasing and takes
arbitrarily small values. Hence all sides shrink along the diagonal.

C\'ordoba \cite{cordoba} proved $W_1$ for $(n,k)=(3,2)$.
Fefferman and Pipher \cite{fp} studied the higher-dimensional covering
problem, and Rey \cite{reyanti} reduced the dyadic problem with
one dependent side to an overlap estimate for antichains.
For $k=2$, Soria \cite[Proposition~6]{soria} disproved global $W_1$
in dimension four. Rey \cite[Section~2]{rey} showed that global
$W_p$ can fail for every $p<n-2$ in dimension $n\ge4$.
By Peral's criterion \cite{peral}, failure of differentiation requires
failure of the weak estimate at every cutoff \cite[Remark~3.3]{oniani}.
For $2\le k\le n/2$, Oniani \cite[Theorem~3.2]{oniani} constructed
a basis of this type failing to differentiate $\gamma(L)$ for every
$\gamma\in\Gamma$ with $\gamma(t)=o(t(\log t)^{n-k})$, in particular
$L(\log L)^{k-1}$.

\smallskip
\noindent\textbf{Oniani's question} \cite[Remark~3.4]{oniani}.
\emph{Let $n\ge4$ and $n/2<k<n$. Does every C\'ordoba-type basis
$\base_{\Lambda_\psi}$ with $k$ free sides differentiate
$L(\log L)^{k-1}(\R^n)$? Equivalently, for every such basis and every
$f\in L(\log L)^{k-1}(\R^n)$, does one have}
\[
  \lim_{\substack{x\in Q\in\base_{\Lambda_\psi}\\ \diam Q\to0}}
     \frac{1}{|Q|}\int_Q f(y)\,dy=f(x)
     \qquad\text{for almost every }x\in\R^n\,?
\]
\noindent
For this support list $R(H)=n-1$ for every $2\le k<n$
(Section~\ref{sec:cordoba-proof}). Thus Conjecture~\ref{conj:joint}
predicts the uniform power $n-2$. For $k=2$ and $n\ge4$ Oniani's
lower bound already gives this power. Section~\ref{sec:earlier-grid}
adapts his grid to obtain it for $2<k\le n-2$ with general monotone sides.

\newpage
\pdfbookmark[3]{Theorem C - Sharp differentiation for C\'ordoba-type bases}{main-bookmark-C}
\begin{main}[Sharp differentiation for C\'ordoba-type bases]\label{main:C}
Let $2\le k<n$.
\begin{enumerate}
\item Every $\Lambda_\psi$ satisfies $W_{n-2}$ with constant depending
only on $n$. For $\gamma\in\Gamma$, all these bases differentiate
$\gamma(L)$ if and only if
\[
 \liminf_{t\to\infty}\frac{\gamma(t)}{t(\log t)^{n-2}}>0.
\]
\item For each $(n,k)$ there is one such basis for which every
$f\in L^1(G)\setminus L(\log L)^{n-2}(G)$ admits a rearrangement satisfying
\[
 \upperav{\Lambda_\psi}{(|f|\circ\omega)}(x)=+\infty
 \qquad\text{for every }x\in G .
\]
The dependent sides are bounded and real analytic on the open positive
orthant, with strictly positive first partial derivatives. Their zero
extensions are smooth and flat on the boundary.
\item For this same basis, if the lower limit in (i) is zero, there
is a nonnegative $f_\gamma\in L^1\cap\gamma(L)$ supported in $\overline G$
with $\upperav{\Lambda_\psi}{f_\gamma}(x)=+\infty$ for every $x\in G$.
\end{enumerate}
\end{main}

\noindent\textbf{Answer to Oniani's question.}
For $\gamma=\Phi_{k-1}$ the ratio in (i) is asymptotic to
$(\log t)^{k-n+1}$. The answer is therefore \emph{yes} for $k=n-1$
and \emph{no} for $n/2<k\le n-2$. In the latter range, (iii) gives
an analytic basis and an $L(\log L)^{k-1}$ function with infinite
upper averages throughout $G$. The first negative case is $(n,k)=(5,3)$,
where three logarithms are necessary and sufficient.

\smallskip
\noindent\textbf{Relation to Martikainen's results.}
Martikainen \cite[Theorem~A]{mart} calls the case $k=n-1$
the Zygmund conjecture and proves it. For smaller $k$, freeing all
but one dependent side gives $W_{n-2}$ by the same theorem.
His $W_{k-1}$ bound \cite[Theorem~8.9]{mart} covers special families,
including monomials with nonnegative exponents and certain recursive
systems. For a fixed shrinking monomial family, Sun et al.\
\cite[Theorem~1.3]{multi} give a rank-dependent differentiation
criterion for Young functions.

Theorem~\ref{main:C} gives the threshold for the full monotone
class. Parts (ii) and (iii) prove sharpness at every cutoff.
For the single analytic basis in (ii), $L(\log L)^{n-2}(G)$
is the largest class of integrable functions on $G$ closed under
moduli and rearrangements that it differentiates.

\subsection{The first open case for general monotone dependence}
For four free sides and four dependent sides, allowing each dependent
side to use all four parameters gives the sharp uniform power six by
the proof of Theorem~\ref{main:C}(i). The following restrictions reduce the permutation
dimension from seven to four. The conjectured power is then three.

\pdfbookmark[3]{Theorem D - The eight-dimensional reduction}{main-bookmark-D}
\begin{main}[The eight-dimensional reduction]\label{main:D}
The assertion $\bZ_{\le4}$ is equivalent to a uniform $W_3$ bound for
\[
 (A,B,C,D,F(A,B,C),P(A,D),Q(B,D),S(C,D))
\]
with arbitrary positive coordinatewise nondecreasing functions $F,P,Q,S$.
The optimal constant for this model equals that of the finite $\bS$
test at the vertices of a tetrahedron, the barycentre of $ABC$ and
the midpoints of $AD,BD,CD$, with no ties in any vertex column.
Finiteness is equivalent to a uniform bound over all $N$ for sums of
at most $N$ monomials per dependent side, with positive coefficients
and nonnegative integer exponents. The same holds for maxima.
\end{main}

\paragraph{Organization.}
Section~\ref{sec:signed} computes the permutation dimension.
Section~\ref{sec:lower-tests} proves necessity, Theorem~\ref{main:A}
and Theorem~\ref{main:B}(i). Section~\ref{sec:inversions} adapts
Martikainen's path criterion. Section~\ref{sec:reduction} proves
Theorem~\ref{main:B}(ii), Proposition~\ref{prop:separation}
and the reduction to eight dimensions.
Section~\ref{sec:differentiation} proves Theorem~\ref{main:C}.
Sections~\ref{sec:equivalence} and~\ref{sec:polynomials} complete
Theorem~\ref{main:D} and give an $O(N^2)$ bound for sums and maxima.

\section{How many orders can vary independently?}\label{sec:signed}
We give a finite test for the universal sets of the joint data
$(P,H)$ in \eqref{eq:joint}. For independent parameters it becomes
a counting formula used in the support reduction.

\begin{theorem}[Signed assignment]\label{thm:signed}
A nonempty set \(I\) is universal if and only if the parameters can be labelled by \(0\)
or \(\pm i\) with \(i\in I\) so that the following hold.
\begin{enumerate}
\item For every \(\sigma\in\{-1,1\}^I\) the prescribed signs \(\pm\sigma_i\) on the
nonzero labels are realized by one affine function on \(P\).
\item For each \(i\in I\), some argument in \(S_i\) is labelled \(+i\), or two
arguments there have opposite nonzero labels \(+j,-j\).
\end{enumerate}
\end{theorem}

\begin{proof}
For sufficiency, assign parameter $v$ the values $\pi_i(a)$ at rows $a$
if labelled $+i$, and $m+1-\pi_i(a)$ if labelled $-i$.
Keep zero-labelled parameters constant. For a pair of distinct rows
$a,b$, use (i) with $\sigma_i=\sgn(\pi_i(b)-\pi_i(a))$. This makes the
sites admissible. A $+i$ argument realizes the desired order for column $i$
by projection. An opposite pair makes all distinct argument tuples
incomparable, allowing arbitrary output values. On finite sites a
consistent assignment extends monotonically by taking the maximum among the
preceding values and a smaller positive default. A selected display reads its
own order, and unselected displays may keep the input values.

Conversely, take $m^{|I|}$ rows indexed by $a\in[m]^I$ for large $m$.
For each $i$ prescribe a strict total order refining the order of $a_i$
and choose one realization of all these orders. For each choice of an unordered
pair of distinct indices in every factor, record the signs (including zeros)
of all $h$ parameter differences between opposite corners, in each of the
$2^{|I|}$ orientations. This is a colouring with at most $3^{h2^{|I|}}$
colours, independently of $m$. There is a product of triples on which all these colours are
constant. Here is the finite argument. With \(c\) colours on pairs one can
successively choose \(c+1\) vertices and one last vertex, each chosen vertex
having just one colour to all later ones. At each step retain a largest
colour class of its neighbours, possible for a sufficiently large initial
set. Two earlier vertices with the same colour and the last give a triple.
For a product, first fix large finite sizes for the preceding factors by
induction. Colour each pair of the last factor by its entire table on the
preceding factors. Extract a triple, then apply induction to that common table.

For each parameter, comparisons of rows differing everywhere now depend only
on their sign vector. If some vector \(s\) gives a tie, so does \(-s\). On a
three-row path with consecutive signs \(s,-s\), put the middle coordinate at
the appropriate extreme in each factor. Assign the two remaining values
to the endpoints in either order independently in each factor.
Transitivity forces all such comparisons to tie. Otherwise the positive
vectors form a half of the sign cube, with the opposite half negative. If
two vectors are positive, any coordinatewise mixture is positive by the
same path argument, using three increasing or decreasing values at agreements.
Closure under mixtures gives the product of the coordinate projections, by
changing one coordinate at a time. A product containing half the cube fixes
exactly one sign. This gives the asserted label.

All sign vectors occur on pairs differing in every factor, giving (i).
If (ii) failed at $i$, set $\sigma_i=+1$. The sign of each other
$\sigma_j$ can be chosen so that every occurrence of a label $\pm j$
in $S_i$ yields a decrease, since both labels cannot occur there.
The only possible nonzero label of absolute value $i$ there is $-i$.
Zero labels give ties on this pair. Thus the $i$th argument tuple weakly
decreases although the prescribed output strictly increases, a contradiction.
\end{proof}

For the identity list, \(r=d\). Indeed all signs on \(d\) independent
homogeneous vectors \((1,p_v)\) can be realized, and a linear dependence
forbids the strict signs of its nonzero coefficients. The same reasoning
implies that any single affine configuration explaining every comparison
for a class has rank at least its permutation dimension. To see this even
when the configuration can change with the family, realize all sign vectors
on disjoint pairs in one table, extending the pair orders separately.

\paragraph{Signed groups for independent parameters.}
Partition any subset of the parameters into groups, each with an arbitrary
sign on each member. Call an output \emph{free} if it sees both signs of one
group. Add the number of free outputs to the maximum number of remaining
outputs matchable to distinct groups they meet. Then \(R(H)\) is the largest
sum so obtained. Indeed nonzero labels with the same absolute value form
groups. Each selected nonfree output requires its own group. Conversely
orient each matched group to give its output a positive argument, and label
unmatched groups by any selected index. Opposite pairs within a group
persist. A score of zero needs no construction. For two parameters, opposing
signs free both joint outputs in \((s,t,F(s,t),G(s,t))\) and allow one
matched display. The two displays cannot both be matched to that same group.

For later use, the finite matching criterion follows by induction. If every
vertex subset on the left has at least its size in neighbours, match a proper
nonempty subset attaining equality first, deleting it and its neighbours.
The condition persists by testing unions with that subset. In the absence
of equality for proper nonempty subsets, any single edge can be removed
with its two endpoints and the induction applied. Empty and singleton
cases are immediate.

\paragraph{Why the constant for \(\mathrm Z\) can depend on \(n\) alone.}
First discard unused arguments. Group the others by identical lists of
incident outputs. On finite tables a group of at least two can be replaced
by two arguments in opposite strict row orders. This allows every output
meeting the group to read arbitrary row values. Keep singleton groups
unchanged. The reduced pattern has at most \(2(2^n-1)\) arguments and has
the same universal columns, since the omitted arguments can conversely
be ignored. This works for finite witnesses of the weak bound as well.
One may therefore take the maximum of the conjectural constants
$C_{h,n}$ over the indicated finite range of $h$.

\section{Necessary logarithms and exact analytic realization}\label{sec:lower-tests}
We first transfer finite tests by preserving strict orders and separating
the corresponding lengths. This proves necessity in
Conjecture~\ref{conj:joint}. For independent parameters we then preserve
the lengths themselves up to arbitrarily small relative errors after a
common diagonal change of scale. This second construction gives
Theorem~\ref{main:A} and the small rectangles needed for Theorem~\ref{main:B}(i).

\subsection{Dyadic comparison and selection}\label{sec:dyadic}
It suffices to bound the union of finitely many strictly successful rectangles,
by compact exhaustion. Truncate the nonnegative input in size and support
first, and then use monotone convergence. For product tests truncate
the nonnegative one-variable factors separately. In each axis use the nested grids
\[
  2^a[j+(-1)^a\delta,j+1+(-1)^a\delta),\qquad
  j,a\in\mathbb Z,\qquad \delta=0,1/3.
\]
Nesting follows from \(3\delta\in\mathbb Z\). At \(a=\lfloor\log_2\ell\rfloor+3\)
the boundary sets are separated by \(2^a/3>\ell\), so some grid contains
the given interval at cost at most eight. Work in each of the \(2^n\) product
grids on disjoint products of top intervals, using terminal averages for \(f\).
Jensen's inequality only decreases the modular, since \(\Phi_p\) is convex.
For instance above one its second derivative for \(p>0\) has the sign of
\(p+\log t\), and the first derivative jumps upwards at one. A depth \(d_i\)
fixes the first \(d_i\) binary digits, called bits, of the normalized coordinate.
Grid depths are nondecreasing in the true depths \(-\log_2\ell_i\). Write
\(F_D\) for the average conditional on the bits of a shape \(D\), and \(F_R\)
for its value on the cell \(R\). Boundaries may be ignored.

In each finite grid test let $M$ denote the maximum over all cells of
the tested shapes. Process the successful cells of mean $>\lambda$ in any
fixed order. Retain a cell if at least half its measure lies outside
the earlier retained union. The new pieces \(E_R\) are disjoint. For any
retained subcollection \(\mathcal G\),
\begin{equation}\label{eq:grid-selection}
 |E_R|\ge |R|/2,\qquad
 \int\Big(\sum_{R\in\mathcal G}\mathbf 1_R\Big)^2
 \lesssim_n\sum_{R\in\mathcal G}|R|,\qquad
 |\{Mf>\lambda\}|\lesssim_n\sum_{R\text{ retained}}|R|.
\end{equation}
Indeed the full dyadic rectangle maximum is bounded by iterated one-variable
maxima. Each has norm at most \(q/(q-1)\) on \(L^q\), \(q>1\), by integrating
\(t|\{Mg>t\}|\le\int_{\{Mg>t\}}|g|\) from the disjoint maximal intervals
against \(qt^{q-2}\,dt\) and applying H\"older. Pair the overlap sum against
a nonnegative $g$ and use, for the full dyadic maximum $M_{\rm rec}$,
\[
 \sum_{R\in\mathcal G}\int_R g
 \le 2\sum_{R\in\mathcal G}\int_{E_R} M_{\rm rec}g
 \le 2\Big(\sum_{R\in\mathcal G}|R|\Big)^{1/2}\|M_{\rm rec}g\|_2.
\]
For the union $\Omega$ of the retained cells, every rejected cell lies in
$\{M_{\rm rec}\ind_\Omega>1/2\}$. The same $L^2$ bound proves the last
part of \eqref{eq:grid-selection}.

\paragraph{Summation.}
In a selected group with \(A<F_R\le 2A\), \(A=2^j\lambda\), \(j\ge 0\),
write \(T_A=1+\log_2^+(f/A)\) with value one at zero. To prove \(W_p\) it
suffices that \(A\sum |R|\lesssim \int fT_A^p\) in each group. Divide by
\(A\) and use \(\sum_{j\ge 0}2^{-j}=2\).

\subsection{Why finite sums can encode arbitrary monotone orders}
Throughout this section coefficients at the listed monomials are strictly
positive. Missing monomials have coefficient zero. All exponents are
nonnegative integers. Uniformity means a common constant for the class.
The next lemma adapts the choice of dyadic generations in
\cite[Lemma~2.2]{multi} to general finite tables, allowing ties to split.

\begin{lemma}[Stretching orders preserves finite tests]\label{lem:order-stretch}
Suppose any finite table of a class of side families can be replaced in a
second class by one preserving each strict column order with arbitrarily
large gaps of log lengths. Ties may be refined. Then every uniform \(W_p\),
\(p\ge 0\), for the second class gives a uniform \(W_p\) for the first, with
only a dimensional and power-dependent change of constant. The same holds
for indicator and product tests separately.
\end{lemma}

\begin{proof}
Enclose a finite menu of strict witnesses for the first class in the \(2^n\)
product grids of Section~\ref{sec:dyadic}. For a length \(\ell\) use exponent
\(\lfloor\log_2\ell\rfloor+3\) in either grid. This choice preserves weak
order independently of placement and costs at most \(8^n\) in volume.
Restrict to one product of top intervals, normalized to measure one. The old
depths \(d_{iu}\) for row \(u\) run from \(0\) to \(D_i\). Only conditional
means on these shapes are used. We may take the largest used depth for \(D_i\).

Round the new lengths down to powers of two. Every dyadic cell of that shape
lies in an actual rectangle of the new family at volume cost at most \(2^n\),
up to null boundaries. Choose the new top intervals large enough and the
strict gaps in base-two logarithms greater than \(2+\max_iD_i\). The new
integer depths \(e_{iu}\) then have \(\min_u e_{iu}\ge D_i\) and satisfy
\[
 d_{iu}<d_{iv}\qquad\Longrightarrow\qquad e_{iv}-e_{iu}\ge D_i .
\]
For each old bit \(j=1,\ldots,D_i\) put a copy in position
\[
 b_i(j)=j+\max\big(\{e_{iu}:d_{iu}<j\}\cup\{0\}\big).
\]
The positions increase strictly. If $d_{iu}<j$, the maximum includes
$e_{iu}$, so $b_i(j)>e_{iu}$. If $d_{iu}\ge j$, every depth in that
maximum is at most $e_{iu}-D_i$, including zero by the top padding.
Thus $b_i(j)\le e_{iu}$ exactly when $j\le d_{iu}$. Splitting ties
cannot expose any extra input bit.

Read off these bits under normalized Lebesgue measure and use fresh tail bits
beyond every tested depth and every copied bit to reproduce the old continuous
coordinate. Pull back the input by this coordinatewise measure-preserving
map. Indeed, each prescription of $q$ distinct binary digits in the
unit interval has measure $2^{-q}$, by partition at the largest of their
positions. Thus, restricting to a new cell fixes precisely the old initial
bits just identified, and the remaining old digits still have all finite
patterns in equal proportions. First for dyadic step functions and then by
$L^1$ approximation, at row \(u\) the conditional
mean is exactly the old conditional mean pulled back, so the union of
successful dyadic cells has the same relative measure and the modular
integral is unchanged. Extend the input by zero off the new top. A witness
at level \(\lambda\) gives an old cell above \(8^{-n}\lambda\), hence a new
actual witness above \(16^{-n}\lambda\). Divide the new Euclidean estimate
by the new top volume and multiply by the old top volume. Sum over disjoint
old tops in each grid and then over grids, using
\(\Phi_p(16^nt)\lesssim_{n,p}\Phi_p(t)\). The map preserves indicators and
products. In the indicator case pull back the original indicator on the old
top, without replacing it by terminal averages. The fresh tail bits give
the same conditional means on tested shapes. Strict finite exhaustion
concludes.
\end{proof}

\begin{theorem}[Positive polynomials suffice]\label{thm:positive-polynomials}
Fix \(P,H\). At any power \(p\ge0\) the uniform weak estimate in the common
class is equivalent to the same estimate when every nondisplay output is an
ordinary positive-coefficient polynomial on its support. The test class
allows arbitrarily many terms and arbitrary degrees. True displays can be
kept. For independent parameter points this equivalence holds on the full
positive orthant. For general \(P\) one may test just finite admissible
parameter sets.
\end{theorem}

\begin{proof}
The restriction is immediate. For the other direction, let a monotone table
have \(N\) rows. Within each argument replace the distinct sites by their
increasing ranks in \(\{1,\ldots,N\}\). Ties keep the same rank. Use the new
site of rank \(m\) given by
\[
 X_v(m)=2^{-L^{N-m}},
\]
where \(L\) is a large integer. This preserves all required parameter
comparisons. Use these actual sites on the displays.

For an output with support \(J\) write \(\mathcal A\) for its set of distinct
argument rank tuples and \(r(a)\) for the increasing rank of the desired
output at \(a\). The map \(r\) is isotone, including ties. Put \(B=2h+2\)
and form
\begin{equation}\label{eq:positive-interpolation}
 P_J(X)=\sum_{a\in\mathcal A} 2^{(Br(a)+|J|)L^N}
              \prod_{v\in J} X_v^{L^{a_v}}.
\end{equation}
At the site \(b\) the base-two logarithm of the summand indexed by \(a\),
divided by \(L^N\), is
\[
 Br(a)+|J|-\sum_{v\in J}L^{a_v-b_v}.
\]
It equals \(Br(b)\) at \(a=b\). If \(a\le b\) it is at most \(Br(b)+h\).
Otherwise it is at most \(BN+h-L<0\) for large \(L\). Consequently
\[
 Br(b)\le L^{-N}\log_2 P_J(X(b))\le Br(b)+h+L^{-N}\log_2 N.
\]
Every prescribed strict gap tends to infinity, including the gaps on the
displays. Apply Lemma~\ref{lem:order-stretch}. With independent parameter points the polynomial
family on the entire orthant contains these sites. In general we need only
the sampled sites. The construction uses at most \(N\) terms per output,
with degree at most \(hL^N\).
\end{proof}

\subsection{A necessary power and a quantitative counterexample}
\begin{theorem}\label{thm:necessary-power}
For \(r=r(P,H)>1\) and \(0\le p<r-1\) the best constant in \(W_p\) over
admissible finite tests with at most \(N\) positive monomials per nondisplay
side is at least
\[
 c_{h,n,p}\,N^{1-p/(r-1)} .
\]
Product indicators suffice. With independent parameters one may use the
whole orthant.
\end{theorem}

\begin{proof}
For an integer $N\ge1$, choose $m\ge0$ maximal with
$J=\binom{m+r-1}{r-1}\le N$. Take the \(J\)
nonnegative integer \(r\)-tuples \(j\) with sum \(m\). Refine each coordinate
order to a strict order and realize the \(r\) orders by Theorem~\ref{thm:signed}. Apply
the construction \eqref{eq:positive-interpolation} to this table. All required comparisons can be
stretched arbitrarily far, with at most \(J\) terms per side. For a selected singleton designated as a display, the
strict output order forces its input order. We can therefore use the
identity in that column. For unselected displays we keep their inputs.

As the source of the bit transfer take lengths \(2^{j_i}\) on these \(r\)
axes and one elsewhere. This auxiliary table need not itself be admissible.
Every strict comparison in it is preserved by the admissible table just
constructed, with gaps as large as required by Lemma~\ref{lem:order-stretch}. Test the maximal
operator on \(\R^n\) with the indicator of \((0,1)^n\) at level \(2^{-m-1}\). The boxes with lower corner zero
have volume \(2^m\) and average \(2^{-m}\). Their outer halves in every
coordinate are disjoint across tuples and each has volume \(2^{m-n}\).
Dividing their total measure by $\Phi_p(2^{m+1})$ gives the
lower bound $c_{n,p}J/(1+m)^p$ for the weak constant. The proof of
Lemma~\ref{lem:order-stretch} passes this lower bound up to a fixed factor to the polynomial
tests. On each product top the restricted indicator is a product
indicator and its coordinatewise pullback has the same property. Now \(J\asymp_r N\) and
\(1+m\asymp_r N^{1/(r-1)}\).
\end{proof}

For \((s,t,F(s,t),G(s,t))\) we have \(r=3\). The supremum of the
\(W_1\) constants over positive-coefficient polynomials \(F,G\) with at
most \(N\) terms each is therefore at least \(c\sqrt N\). Each fixed pair
satisfies \(W_1\) by Section~\ref{sec:insertion}. For the eight-side list $r=4$ and the same test
at $p=3$ gives only $J/(1+m)^3\asymp1$. For \(r=1\) a single rectangle gives the elementary
linear lower gauge by testing a subrectangle of relative measure \(2/t\) at
level \(1/t\) for \(t>2\).

\subsection{Embedding finite samples at arbitrarily small scales}\label{sec:embed}

Fix a support list \(H=(S_1,\ldots,S_n)\) and a set \(\cD\) of designated
displays, at most one per parameter. For \(i\in \cD\) write \(S_i=\{v(i)\}\).
A \emph{finite rational table} consists of rows
\((x^u,y^u)\in\mathbb Q_{>0}^h\times\mathbb Q_{>0}^n\), \(1\le u\le M\),
such that
\[
 y_i^u=x_{v(i)}^u\quad(i\in \cD),\qquad
 x_{S_i}^u\le x_{S_i}^{u'}\ \Longrightarrow\ y_i^u\le y_i^{u'}
 \quad(i\notin \cD).
\]
All vector inequalities are coordinatewise. In particular two equal
argument tuples for an output must give equal values of that output.
A single collection of functions will reproduce all these finite samples
up to arbitrarily small relative errors after rescaling.

\begin{lemma}[Simultaneous realization of finite tables]\label{lem:embedding}
For every \(H,\cD\) as above there is one system \(\psi\) with
\(\psi_i(x_{S_i})=x_{v(i)}\) for \(i\in \cD\). For each \(i\notin \cD\),
\(\psi_i\) is positive, bounded and real analytic on \((0,\infty)^{S_i}\),
with strictly positive first partial derivatives there. Its extension by
zero is \(C^\infty\) on \(\mathbb R^{S_i}\) and all its derivatives vanish
on the boundary of the positive orthant.

For every finite rational table and every \(\varepsilon,\rho>0\) there
are \(\delta,\eta>0\) such that, with \(T\) the diagonal map having entries
\(\delta\) on \(\cD\) and \(\eta\) elsewhere, the actual side vectors
\(\ell^u=(\psi_i(\delta x_{S_i}^u))_{i=1}^n\) satisfy
\begin{equation}\label{eq:small-table}
 Ty^u\le \ell^u\le (1+\varepsilon)Ty^u,\qquad
 \|\ell^u\|_2<\rho\qquad(1\le u\le M).
\end{equation}
On the display coordinates \(\ell_i^u=(Ty^u)_i\) exactly.
\end{lemma}

\begin{proof}
If all columns are displays, take the identities and choose \(\delta\)
small enough. Otherwise enumerate the countably many finite rational
tables, repeating each infinitely often. Write
\((x^{j,u},y^{j,u})_{u=1}^{M_j}\) for table \(j\), \(j\ge1\), and set
\[
 \varepsilon_j=2^{-j-4},\qquad
 b_j=\min_{i\notin \cD,\,1\le u\le M_j}y_i^{j,u}>0.
\]

\emph{Interpolation of one column.}
Fix \(j\) and \(i\notin \cD\). Let \(\mathcal A\) be the set of distinct
tuples \(a=x_{S_i}^{j,u}\), with assigned values \(y(a)=y_i^{j,u}\).
For \(a\in\mathcal A\) and \(v\in S_i\) choose
\[
 \max\big(\{b_v:b\in\mathcal A,\ b_v<a_v\}\cup\{0\}\big)
       <\theta_{a,v}<a_v .
\]
For an integer \(m\ge1\) and positive \(z\) define
\[
 g_{a,m}(z)=\prod_{v\in S_i}\exp\!\big[-(\theta_{a,v}/z_v)^m\big],
 \qquad
 G_{U,m}(z)=1-\prod_{a\in U}\big(1-g_{a,m}(z)\big).
\]
At each \(b\in\mathcal A\), \(g_{a,m}(b)\) tends to
\(\mathbf 1_{\{b\ge a\}}\) as \(m\to\infty\). In fact every ratio is
strictly below one if \(b\ge a\), and at least one is strictly above one
otherwise. For any upper set \(U\subseteq\mathcal A\), the point \(b\)
dominates an element of \(U\) if and only if \(b\in U\). Hence
\(G_{U,m}(b)\to\mathbf 1_U(b)\).

List the distinct heights together with zero as
\(0=t_0<t_1<\cdots<t_l\). Each \(U_\nu=\{a\in\mathcal A:y(a)\ge t_\nu\}\)
is a nonempty upper set. Put
\[
 P_{i,j}(z)=(1+3\varepsilon_j/2)
       \sum_{\nu=1}^l(t_\nu-t_{\nu-1})G_{U_\nu,m}(z).
\]
Choose \(m\) large enough for this finite sample that
\[
 (1+\varepsilon_j)y(a)\le P_{i,j}(a)
             \le (1+2\varepsilon_j)y(a)\qquad(a\in\mathcal A).
\]
This is possible since the limiting sum before multiplication is \(y(a)>0\).
On the open orthant each \(g_{a,m}\) lies strictly between zero and one
and has positive first partial derivatives. Differentiating the product
in \(G_{U_\nu,m}\) therefore shows that each first partial of \(P_{i,j}\)
is strictly positive.

Extend each one-variable exponential factor by zero on the nonpositive
axis. Its positive-order derivatives on the positive axis are polynomials
in \(1/z_v\) times the exponential. They are bounded and vanish to all
orders at zero. Since every term in the expansion of \(G_{U,m}\) contains
at least one \(g_{a,m}\), each profile so extended is zero outside the
positive orthant, is smooth and flat at its boundary, and has bounded
derivatives of every order.

\emph{Choice of scales.}
Use one scale \(0<\delta_j<2^{-j}\) for all parameters of table \(j\).
Set \(\eta_j=\delta_j^{j+1}\), let \(T_j\) denote the diagonal map in the
statement for these two scales, and write
\[
 D_{i,j}(z)=\eta_j P_{i,j}(z/\delta_j),\qquad
 \psi_i(z)=\sum_{j\ge1}D_{i,j}(z)\qquad(i\notin \cD).
\]
The display functions remain the identities. Choose \(\delta_j\) successively
so small that for every \(i\notin \cD\) and all rows of table \(j\) the
following conditions hold.
\begin{enumerate}[label=(\alph*)]
\item \(\displaystyle
 \sum_{t<j}D_{i,t}(\delta_j x_{S_i}^{j,u})
      \le\varepsilon_j\eta_j b_j.\)
\item \(\|D_{i,j}\|_\infty\le 2^{-j}\varepsilon_t\eta_t b_t\) for each
\(t<j\), and \(\|\partial^\alpha D_{i,j}\|_\infty\le 2^{-j}\) for every
multi-index \(\alpha\) with \(0\le|\alpha|\le j\).
\item The complex formula for \(D_{i,j}\), using the exponentials on
nonzero complex coordinates, has modulus at most \(2^{-j}\) whenever
\(|z_v|\ge 1/j\) for all \(v\in S_i\).
\item \(\|T_j y^{j,u}\|_2<2^{-j-1}\).
\end{enumerate}
For (a) the finite earlier sum is flat at the origin, so on each of the
finitely many rays it is \(o(\delta_j^{j+1})\). For (b) a derivative of
order \(|\alpha|\le j\) has scale factor \(\delta_j^{j+1-|\alpha|}\).
For (c) the finitely many exponentials in \(P_{i,j}(z/\delta_j)\) involve
powers of \(\theta_{a,v}\delta_j/z_v\), whose moduli tend to zero uniformly
on the stated region for fixed \(j\). Thus the profile there stays bounded
as \(\delta_j\) decreases, before multiplication by \(\eta_j\). Condition
(d) follows by shrinking both scales.

For fixed \(\alpha\), the tail starting at \(j\ge\max(1,|\alpha|)\) of the
series of \(\alpha\)-derivatives is uniformly summable by (b), including
\(\alpha=0\). Thus one can differentiate the series term by term on the
whole real space.
This gives a bounded smooth function with the claimed zero extension and
flatness. Each first partial is strictly positive in the interior because
all its summands are strictly positive. For any positive point choose a
complex polydisc about it whose closure avoids every coordinate hyperplane.
Each summand is holomorphic there since all powers \(m\) are integers.
The minimum of all coordinate moduli on the closure is positive, so (c)
bounds the tail uniformly there by a geometric series. The sum is therefore
holomorphic on the polydisc, proving real analyticity on the open orthant.

\emph{Approximation on the samples.}
At \(\delta_j x_{S_i}^{j,u}\) the \(j\)-th summand is between
\((1+\varepsilon_j)\eta_j y_i^{j,u}\) and
\((1+2\varepsilon_j)\eta_j y_i^{j,u}\). By (a) the earlier terms contribute
at most \(\varepsilon_j\eta_j b_j\). By (b) the later terms contribute at most
\(\sum_{t>j}2^{-t}\varepsilon_j\eta_j b_j\le\varepsilon_j\eta_j b_j\).
Consequently the side vector is between \(T_j y^{j,u}\) and
\((1+4\varepsilon_j)T_j y^{j,u}\), with exact equality to the former on
\(\cD\). By (d) its Euclidean norm is below \(2^{-j}\). For the prescribed
table take a repetition with \(4\varepsilon_j\le\varepsilon\) and
\(2^{-j}<\rho\). This gives \eqref{eq:small-table}.
\end{proof}

\subsection{Exact constants at small scales}\label{sec:exact}

\begin{proof}[Proof of Theorem~\ref{main:A}]
Take the system of Lemma~\ref{lem:embedding}. Fix $\gamma\in\Gamma$ and
$\rho>0$. Denote $C[\gamma;\Lambda_H(\psi)^{<\rho}]$ by $C$. Inclusion
gives $C\le\sup_\varphi C[\gamma;\Lambda_H(\varphi)]$. For the reverse
inequality assume $C<\infty$. Fix $\varphi$, a level $\lambda>0$ and
an input $f$ with $\int\gamma(|f|/\lambda)<\infty$. The growth of
$\gamma$ at infinity gives local integrability. We compare strict
level sets directly, since Jensen's inequality need not hold for $\gamma$.

Take finitely many rectangles $Q_u$ with side vectors
$z^u\in\Lambda_H(\varphi)$ and averages of $|f|$ exceeding $\lambda$.
For each $u$ choose $\xi^u$ with $z_i^u=\varphi_i(\xi^u_{S_i})$
for all $i$. Choose $\varepsilon>0$ so small that all these averages exceed
$(1+\varepsilon)^{2n}\lambda$. We first make a rational table with the
designated displays and $z^u\le y^u\le (1+\varepsilon)z^u$.
For each designated singleton $i$ with $S_i=\{v\}$, relabel the distinct
sampled arguments $t=\xi^u_v$ by strictly increasing rationals in
$(\varphi_i(t),(1+\varepsilon)\varphi_i(t))$. Choose disjoint ordered
subintervals for the finitely many distinct output levels, then split
ties in order of the original arguments. Equal arguments receive the
same rational. Use these rationals as the displayed lengths. Each
parameter has at most one designated display. Relabel the remaining
arguments by positive integer ranks. In each nondisplay column round the
distinct lengths up to rationals within the same relative error, preserving
orders and equalities. All argument comparisons are unchanged, giving the
required consistent table. Exact agreement on the displays in
Lemma~\ref{lem:embedding} refers to the relabelled table $y$, which
may differ from $z$ even on the displays.

Apply \eqref{eq:small-table} with $\varepsilon,\rho$. The actual lengths
$\ell^u$ satisfy
\[
 Tz^u\le\ell^u\le (1+\varepsilon)^2 Tz^u,\qquad \|\ell^u\|_2<\rho.
\]
Use $g=f\circ T^{-1}$ for the same diagonal map $T$ on every row.
The mean on $TQ_u$ is unchanged. Enlarging $TQ_u$ concentrically to the
lengths $\ell^u$ costs a factor at most $(1+\varepsilon)^{2n}$ in volume,
so the mean of $|g|$ is still above $\lambda$. Hence
\[
 (\det T)\Big|\bigcup_u Q_u\Big|
 \le C\int_{\R^n}\gamma(|g|/\lambda)
 = C(\det T)\int_{\R^n}\gamma(|f|/\lambda).
\]
Cancel the determinant. Each compact subset of the strict level set admits
such a finite cover. Inner regularity gives the reverse bound with exactly
$C$. No change of level was used. Take $\gamma=\Phi_p$ for the stated
equalities at all powers.
\end{proof}

\paragraph{Strong norms and Tauberian constants.}
For $1<q<\infty$ and $0<\alpha<1$ put
\[
 N_q(\Lambda)=\|M_\Lambda\|_{L^q\to L^q},\qquad
 H_\alpha(\Lambda)=\sup_{0<|E|<\infty}
       \frac{|\{M_\Lambda\ind_E>\alpha\}|}{|E|}.
\]
For either functional $J=N_q$ or $J=H_\alpha$, the very same system satisfies
\[
 J\big(\Lambda_H(\psi)^{<\rho}\big)=\sup_\varphi J(\Lambda_H(\varphi))
 \qquad(\rho>0).
\]
For $H_\alpha$ apply the preceding argument to indicators at level $\alpha$.
For $N_q$ take a finite family $\mathcal F$ of rectangles from
$\base_{\Lambda_H(\varphi)}$ and $f\in L^q$. The construction above gives
\[
 M_{\Lambda_H(\psi),\rho}(f\circ T^{-1})(Tx)
 \ge (1+\varepsilon)^{-2n}
       \max_{Q\in\mathcal F}\ind_Q(x)\,\avgR{Q}{|f|}.
\]
Taking $L^q$ norms in $x$ cancels the change of volume, since
$\|f\circ T^{-1}\|_q=(\det T)^{1/q}\|f\|_q$. Let
$\varepsilon\downarrow0$ and exhaust by finite families. Indeed, at
each positive rational level a countable subcollection of the open
witnessing rectangles covers the level set. The union of these collections
therefore recovers $M_{\Lambda_H(\varphi)}f$ as an increasing limit of finite maxima.
The opposite inequality is inclusion. For related equalities of
Tauberian constants in continuous, discrete and ergodic settings, see
Hagelstein and Parissis \cite[Lemmas~1--3]{hp}.

\subsection{A lower bound for every diameter truncation}\label{sec:halo}
The following estimate keeps track of both the size of the test set and
the height of the averages. This allows us to work without a doubling
assumption on the modular function.

\begin{theorem}[Small-scale lower bound]\label{thm:halo}
Let $r=R(H)\ge2$ and fix the system from Lemma~\ref{lem:embedding}.
For every integer $m\ge1$ and every $\rho>0$ there are a box $E$ of positive
measure and a finite union $D$ of open boxes, both in
$(0,\min\{\rho,1\})^n$, satisfying
\begin{equation}\label{eq:halo}
 D\subset\{M_{\Lambda_H(\psi),\rho}\ind_E>2^{-m-2}\},\qquad
 |D|\ge 2^{m-n}\binom{m+r-1}{r-1}|E|.
\end{equation}
There is also an axis-parallel box $Q_*$ containing both sets, with
$\diam Q_*<\sqrt n\,\rho$ and $|E|/|Q_*|=2^{-mr}$. The system is independent
of both $m$ and $\rho$.
\end{theorem}

\begin{proof}
Choose a universal set $I$ of $r$ columns. Use as rows the vectors
\[
 j\in\N_0^I,\qquad \sum_{i\in I}j_i=m,\qquad
 J=\binom{m+r-1}{r-1},
\]
where $\N_0=\{0,1,\ldots\}$ and $J$ counts the rows. In column $i\in I$ prescribe a
strict order refining the order of $j_i$. Universality gives common sites and
monotone maps realizing all these orders.

We explain how to obtain a rational table with the designated displays.
Put $\tau=1/(8n)$. Replace the distinct values of each parameter
by rational numbers preserving their order and equalities. If its display
belongs to $I$, place its value in $[2^{j_i},(1+\tau)2^{j_i}]$ on row $j$ in
the prescribed strict order. This is possible because strict output
order for a singleton forces the same strict order of its argument.
For every other parameter use $[1,1+\tau]$. Keep the displays equal to these
new parameters. Give each selected nondisplay column the values $2^{j_i}$
and the other nondisplay columns the constant value one. Relabelling parameters
preserved all tuple comparisons, and coarsening a selected order by tying
consecutive levels preserves monotonicity. Hence this is a consistent table.

Let $B_j$ be the open box with lower corner zero and these lengths on row $j$.
Then $(0,1)^n\subseteq B_j$ and $|B_j|\le (1+\tau)^n2^m$. Also $B_j$ contains
\[
 D_j=\prod_{i=1}^n I_{i,j},\qquad
 I_{i,j}=
 \begin{cases}
 (2^{j_i-1},2^{j_i}),&i\in I,\\
 (1/2,1),&i\notin I .
 \end{cases}
\]
These sets are pairwise disjoint since two rows differ in a selected coordinate.
Each has measure $2^{m-n}$.

Apply Lemma~\ref{lem:embedding} with $\varepsilon=\tau$ and cutoff $\min(\rho,1)$.
The same diagonal map $T$ works for all rows. Put $E=T((0,1)^n)$ and
$D=\bigcup_j TD_j$. The actual box $Q_j$ with lower corner zero on row $j$
satisfies
\[
 E\cup TD_j\subseteq TB_j\subseteq Q_j\subseteq (1+\tau)TB_j,\qquad
 \diam Q_j<\min(\rho,1).
\]
In particular $Q_j\subset(0,1)^n$. Since $|E|=\det T$, we have
\[
 |Q_j|\le (1+\tau)^{2n}2^m |E|\le e^{1/4}\,2^m |E|<4\cdot 2^m |E|,
 \qquad \frac{|D|}{|E|}=\sum_j |D_j|=2^{m-n}J .
\]
The first estimate gives the strict average bound on every $TD_j$, and
the second uses disjointness after the common change of scale.
Finally let $Q_*=T(\prod_i(0,b_i))$, with $b_i=2^m$ on $I$ and $b_i=1$
elsewhere. This contains $E$ and $D$, and $|Q_*|=2^{mr}|E|$.
For each $i\in I$ there is a row with $j_i=m$, so the $i$th side of $Q_*$
is bounded by the corresponding side of that row's $Q_j$. On other axes
any row works. Every side of $Q_*$ is thus shorter than $\min\{\rho,1\}$,
which proves both the localization and the diameter assertion.
\end{proof}

\subsection{Sharpness under rearrangements}\label{sec:resonance}

For the planar strong basis, Stokolos \cite{stokolos} constructed, for
each $f\in L^1([0,1]^2)\setminus L\log L([0,1]^2)$, an equimeasurable function
whose upper averages are infinite almost everywhere. Oniani
\cite[Theorems~1 and~4]{resonance} proved a general resonance theorem
and applied it to rotations of the basis of rectangles with at most
$k$ distinct side lengths. In our setting the same analytic system
works for every input outside $L(\log L)^{R(H)-1}$ in $L^1(G)$, even
when the corresponding upper bound is open.

\begin{proof}[Proof of the rearrangement assertion of Theorem~\ref{main:B}]
Fix $H$, the designated displays and $r=R(H)\ge2$. Put
$\Lambda=\Lambda_H(\psi)$ for the system of Lemma~\ref{lem:embedding},
$\mathcal B=\base_\Lambda$ and $\Phi=\Phi_{r-1}$. The basis is translation
invariant and contains rectangles of arbitrarily small diameter by
\eqref{eq:small-table}. Also $\Phi(t)/t\to\infty$ and
$\Phi(2t)\le2(1+\log 2)^{r-1}\Phi(t)$.

\emph{Verification of the resonance hypothesis.}
For the singleton family $\{\mathcal B\}$, the $M_\Phi$ condition of
Oniani \cite[pp.~101--102, Theorem~1]{resonance} asks for the following
sets at every $h>1$ and $\epsilon>0$. There must be a box $Q_*$ of
diameter $<\epsilon$ and sets $E,P\subset Q_*$ with
\[
  |E|\ge c(h)|Q_*|,\quad P\subset\{M_{\Lambda,\epsilon}(h\ind_E)>1\},
  \quad |P|\ge c\Phi(h)|E|.
\]
Here $c>0$ is uniform, $0<c(h)<1$ is independent of $\epsilon$ and $P$ must
be a union of open dyadic boxes of a common order.

For $h\ge8$ take $m=\lfloor\log_2 h\rfloor-2$ and $0<\rho<\epsilon/\sqrt n$.
Then $h/8<2^m\le h/4$ and $1+\log h\lesssim m$. Theorem~\ref{thm:halo}
gives $E,D,Q_*$ with the required diameter and $|E|/|Q_*|=2^{-mr}$. Since
the level in \eqref{eq:halo} is strict,
\[
 D\subset\{M_{\Lambda,\epsilon}(h\ind_E)>1\},\qquad
 |D|\gtrsim_n 2^m m^{r-1}|E|\gtrsim_n\Phi(h)|E|.
\]
Take for $P$ the union of all open dyadic cubes of one sufficiently fine
order contained in $D$. They cover at least half of $D$ in measure,
by openness and the nullity of dyadic boundaries. For $1<h<8$ take
$E=Q_*$ to be a basis rectangle of diameter $<\epsilon$, and approximate
its interior in the same way. Its average of $h\ind_E$ is $h>1$ and
$\Phi$ is bounded on this range. Thus one may use $c(h)=1/2$ in this
case and $c(h)=2^{-mr}$ in the preceding case.

By \cite[Theorem~1]{resonance}, every $f\in L^1(G)\setminus\Phi(L)(G)$
therefore admits a rearrangement of $|f|$ with infinite upper averages
almost everywhere on $G$. Doubling identifies the modular class here
with the class defined by allowing a constant rescaling of the input.

\emph{Reserving part of each level.}
Oniani \cite[Remark~1, p.~109]{resonance} notes that countable
families admit the everywhere conclusion. We detail the passage for
our singleton family, keeping the same distribution of $|f|$.
Choose $j_0\ge1$ with $|\{|f|\ge2^{j_0}\}|<1/2$ and put
\[
 F_j=\{x\in G:2^j\le |f(x)|<2^{j+1}\},\qquad \mu_j=|F_j|\quad(j\ge j_0).
\]
By doubling, $\sum_j\mu_j\Phi(2^j)=\infty$. Take measurable
$A_j\subset F_j$ with $|A_j|=\mu_j/2$. The function
$v=\sum_j2^j\ind_{A_j}$ lies in $L^1(G)\setminus\Phi(L)(G)$.
Apply the almost-everywhere conclusion to $v$ and write $g=v\circ\omega_0$.
Thus $g$ takes values in $\{0\}\cup\{2^j:j\ge j_0\}$, with
$|\{g=2^j\}|\le\mu_j/2$, and $\upperav{\Lambda}{g}=+\infty$ a.e. in $G$.

\emph{Removing the exceptional set and matching the levels.}
Choose a null set $Z\subset G$ such that
$\upperav{\Lambda}{g}=+\infty$ on $G\setminus Z$.
For each $j$ with $\mu_j>0$ cover $Z$ by an open $U_j\subset G$ of measure
at most $\mu_j/2$. For the other indices set $U_j=\varnothing$. Define
\[
 w=\max\big\{g,\sup_{j\ge j_0}2^j\ind_{U_j}\big\},\qquad
 B_j=\{w=2^j\}.
\]
Since $\sum_j |U_j|<\infty$, the set on which $w$ is infinite is null.
Moreover $B_j\subset\{g=2^j\}\cup U_j$, so $|B_j|\le\mu_j$. For each
positive-measure $B_j$ take a subset $F'_j\subset F_j$ of measure $|B_j|$.
Map $B_j$ onto $F'_j$ by a measure-preserving bijection, using the
isomorphism theorem for Lebesgue sets \cite[Theorem~A, p.~107]{resonance}.
Match the complements in $G$ in the same way. Both have measure
greater than $1/2$. If an isomorphism is initially defined only on
conull subsets of the two pieces, remove from its domain a null
set of cardinality continuum and from its range the image of that
set. Such a null set exists inside any positive-measure Lebesgue
set by the Cantor set construction. The two exceptional null sets
now have the same cardinality. An arbitrary bijection between them is
measurable in both directions by completeness. On the domain
side the complement includes all null levels $B_j$ and $\{w=\infty\}$.
Extend the resulting map $\omega$ by the identity off $G$. On every
matched level $B_j$, $\omega(x)\in F'_j$ gives $|f|(\omega(x))\ge 2^j$.
On the remaining domain $w=0$ almost everywhere. Hence
$|f|\circ\omega\ge w$ a.e. on $\R^n$.

On $G\setminus Z$ the claim follows by comparison with $g$. At $x\in Z$, for each
$j$ with $\mu_j>0$ all sufficiently small rectangles containing $x$ lie
in $U_j$. Their averages of $|f|\circ\omega$ are at least $2^j$, since the
same a.e. comparison suffices for the integral over every rectangle.
Such indices are unbounded, proving the claim for every $x\in G$.
\end{proof}

\begin{corollary}[Failure along a subsequence of heights]\label{lem:divergence}
For the same $\Lambda$ and $r\ge2$, suppose $\gamma\in\Gamma$ and
$\liminf_{t\to\infty}\gamma(t)/\Phi_{r-1}(t)=0$. There is a nonnegative
$f_\gamma\in L^1\cap\gamma(L)$ supported in $\overline G$ with
$\upperav{\Lambda}{f_\gamma}=+\infty$ everywhere in $G$.
\end{corollary}

\begin{proof}
Put $\Phi=\Phi_{r-1}$. As $t/\Phi(t)\to0$, we may choose $t_j\uparrow\infty$
with $\Phi(t_j)\ge 2^{j+1}$ and
$(\gamma(t_j)+t_j)/\Phi(t_j)\le 2^{-j}$ for $j\ge1$.
Choose disjoint measurable $E_j\subset G$ of measure $1/\Phi(t_j)$.
Then $f=\sum_j t_j\ind_{E_j}$ satisfies
\[
 \int_G(\gamma(f)+f)\le\sum_j2^{-j},\qquad \int_G\Phi(f)=\sum_j1=\infty.
\]
Use the preceding rearrangement for $f$ and take $f_\gamma=f\circ\omega$.
Both finite integrals are preserved exactly. This step requires no doubling
or convexity of $\gamma$.
\end{proof}

\section{Upper bounds from ordered subdivisions}\label{sec:inversions}
\subsection{An inversion criterion}
A \emph{word} orders all bits of a finite product grid, respecting generations
on each axis. Identify a shape $P$ with the bits it fixes and write $i(e)$
for the axis of bit $e$. We first translate Martikainen's path criterion
into a condition on words.

\begin{theorem}[Inversion criterion]\label{thm:inversions}
For each tested shape $P$ choose a word $<_P$ with $P$ as a prefix.
Suppose there are $b_i=(1,p_i)\in\R^r$, $1\le r\le n$, such that for each
ordered pair of incomparable shapes $P,Q$ some $h\in\R^r$ gives
$\beta_i=\langle b_i,h\rangle$ satisfying
\begin{align}
 \beta_i\big(d_i(Q)-d_i(P)\big)&>0
   &&\text{if } d_i(Q)\ne d_i(P),\label{eq:depth-sign}\\
 \beta_{i(e)}&<\beta_{i(g)}
   &&\text{if } e<_P g,\quad g<_Q e.\label{eq:inversion}
\end{align}
Then the dyadic maximum satisfies $W_{r-1}$ with a constant depending
only on $n$. The vectors and words may be chosen anew for each finite test.
\end{theorem}

\begin{proof}
For $r=1$ all $\beta_i$ coincide, so \eqref{eq:depth-sign} precludes
incomparable shapes. The maximal successful cells are then disjoint.
For $r\ge2$ normalize the top box to the unit cube and extend the input
by zero. Apply \cite[Theorem~7.1]{mart} in $n$ one-dimensional factors
with points $p_i\in\R^{r-1}$. In any subfamily discard from all words the
bits beyond its coordinatewise maximal depths. The suffix after each target
is now a path adding one bit at a time up to those depths.

For intersecting incomparable cells of shapes $P,Q$ take any depths $u,v$
on their paths. If $v_i>u_i$ and $v_j<u_j$, the bit $e=(j,v_j+1)$ is in
the first prefix only and $g=(i,u_i+1)$ is in the second only. Thus
$e<_P g$ and $g<_Q e$ in the original words. Writing $h=(h_0,\theta)$,
\eqref{eq:inversion} gives $\theta\cdot p_i>\theta\cdot p_j$.
The same $\theta$ works for all $u,v$ of this pair, as required in
\cite[(7.1)]{mart}. The cited bound gives the claim since
$\log(e+t)\asymp 1+\log^+t$.
\end{proof}

\subsection{Inserting a family of ordered bits}\label{sec:insertion}
We adapt the separation of scales in the proof of
\cite[Theorem~8.9(2)]{mart}. Split the axes into an old set and
a final set. Use true
depths \(x_i=-\log_2\ell_i\) throughout a finite test, before passing to
grid depths \(d_i\). The latter are nondecreasing functions of the former
by Section~\ref{sec:dyadic}. Repetitions can be retained during the construction and a
representative of each rounded shape chosen at the end. We use \(\Delta\)
for the value at \(Q\) minus the value at \(P\).

\begin{lemma}[Adding one dimension]\label{lem:add-dimension}
On each finite test suppose there are nonzero linear forms \(a_i\) for the
old coordinates and linear forms \(u_j\) for the final coordinates, on
\(\mathbb R^s\), \(s\ge1\). For the hypothesis only the final coordinates
need words, with their prescribed prefixes. For each ordered pair of
incomparable rounded shapes suppose some \(z\in\mathbb R^s\) satisfies the
following strict inequalities.
\begin{enumerate}
\item \(a_i(z)\) has the sign of \(\Delta x_i\) whenever this change is
nonzero in an old coordinate.
\item \(u_j(z)<u_l(z)\) for every inversion from \(j\) to \(l\) in the final
words, in the sense of \eqref{eq:inversion}.
\end{enumerate}
Then the whole family satisfies \(W_s\) uniformly in the forms, the finite
sets and the grid depths.
\end{lemma}

\begin{proof}
If \(s\ge n-1\) the rectangular bound proved just below suffices. Otherwise
fix one witness for each required comparison and perturb it to avoid
all the old kernels. This preserves the strict inequalities.
Number the old coordinates \(1,\ldots,m\). Since there are only
finitely many witnesses we can choose positive \(L_i\) successively so that
at every witness
\[
 \max_j|u_j(z)|+2<|L_1a_1(z)|<\cdots<|L_ma_m(z)|.
\]
If \(m=0\) this condition is void. A maximum of absolute values over an
empty set means zero. For \((v,z)\in\mathbb R^{1+s}\) use the normalized
forms
\[
 \beta_i=v+L_i a_i(z)\ \text{ on the old set},\qquad
 \beta'_j=v+u_j(z)\ \text{ on the final set}.
\]
Write \(U=\max_j |u_j(z)|\) for the current pair, taking zero for an empty
set. A final chain losing a bit has smaller \(u\) than any final chain
gaining a bit. Indeed the lost bit preceded the gained one at \(P\) and
follows it at \(Q\). We can therefore place \(-v\) strictly between the
two groups, with \(|v|\le U+1\). For a missing group use the appropriate
exterior gap, and take \(v=0\) if both are empty. All old signs survive,
and \eqref{eq:depth-sign} holds.

Form the full word by writing first the old target blocks in decreasing
index order, then the entire final word, then the remaining old blocks in
increasing index order. Keep generation order within each block. The
required prefix is present. In a comparison involving an old bit, let
\(i\) be the largest old index involved. A bit of \(i\) precedes the other
bit exactly when it is in the target, unless both bits have the same index,
in which case no inversion is possible. If it moves from before to after,
it is lost and \(L_i a_i(z)\) is negative with strictly larger magnitude
than the other unshifted value. The reverse move has positive sign and the
same dominance. Adding \(v\) preserves the strict order. The hypotheses
handle inversions wholly within the final word. Theorem~\ref{thm:inversions} and the grid
transfer prove the result. In particular the possibly very large \(L_i\)
do not enter the constant.
\end{proof}

\paragraph{The rectangular bound.}
If \(M\) has \(W_d\) then freeing a fresh independent axis costs at most
one extra logarithm. On a product grid use \(M(M_1 f)\), where \(M_1\)
acts only in the fresh axis. Discard the part with \(M_1f\le\lambda/2\)
and use \(W_d\) at \(\lambda/2\) on the rest. By truncation
\(\lvert\{M_1f>u\}\rvert\le(2/u)\int_{\{f>u/2\}}f\).
Layer integration with the derivative of \(\Phi_d(2u/\lambda)\), including
the initial term at \(\lambda/2\), gives a multiple of
\[
 \lambda^{-1}\int_{\{f>\lambda/4\}} f
 \left(1+\int_{\lambda/2}^{2f}(1+\log(2u/\lambda))^d\frac{du}{u}\right)
 \lesssim_d \int\Phi_{d+1}(f/\lambda).
\]
The first axis has \(W_0\) by disjoint maximal intervals. Thus \(n\)
independent axes give \(W_{n-1}\). For an axis of fixed depth one may
average first and apply Jensen on its slices.

\paragraph{Fixed numbers of monomials.}
We record why the growth in Theorem~\ref{thm:necessary-power} concerns
uniformity in the number of terms. Suppose $h$ parameters are displayed
on the full positive orthant and each remaining side is a sum of at most
$N$ positive monomials with nonnegative exponents. Replace each sum by
$N$ times a largest term. The resulting rectangles enclose the original
ones at volume cost at most $N^{n-h}$. For each of at most $N^{n-h}$
choices, the enlarged family satisfies $W_{h-1}$ by
\cite[Theorem~1.1]{multi} or \cite[Theorem~8.10]{mart}, since the
displays give rank $h$ and increasing all parameters gives comparable
vectors. A fixed multiplier in any side is removed by a diagonal change
of variables. The case $h=1$ follows from nesting in each dyadic grid.
Thus $W_{h-1}$ holds for fixed $N$ with a constant that may depend on $N$.
The displays alone force the power $h-1$ by
\cite[Lemma~8.13]{mart} when $h<n$, and by the rectangular example
in the proof of Theorem~\ref{thm:necessary-power} when $h=n$.

\subsection{A direct comparison argument for a simplex}
Successive monotone outputs are treated in \cite[Theorem~8.9(2)]{mart}.
Here we work directly with affine comparisons, allowing arbitrary ties.
No extension to successive monotone functions is needed.

\begin{theorem}[A segment ending at a vertex]\label{thm:segment}
Take a simplex with vertices \(v_1,\ldots,v_k\), \(k\ge2\), and add
\(q_1,\ldots,q_l\), where \(l\ge1\), \(q_1\) belongs to the simplex
and \(q_{j+1}\in[q_j,v_k]\) for \(1\le j<l\). Every family satisfying the
pairwise affine sign condition for these points satisfies \(W_{k-1}\) uniformly. The assertion includes repeated
comparison points.
\end{theorem}

\begin{proof}
Take as old axes the first \(k-1\) vertices and as final axes the ordered
list
\[
 v_k,\ q_l,\ q_{l-1},\ \ldots,\ q_1 .
\]
Choose one true representative of each rounded shape, and sort the shapes
lexicographically by their true final depths, breaking ties arbitrarily.
In a forward comparison of distinct final tuples, the nonzero changes
start positive and have at most one change of sign, by the affine witness
on this ordered segment. In fact the sign condition for lengths
also holds for true depths upon negating the affine witness.
The same exclusion of a minus followed by a plus
holds after rounding.

Use the ordering of \cite[Lemma~7.8]{mart}. Start with the final bits
in decreasing axis order and increasing generation on each axis.
At each row stably move the target bits to the
front, preserving both internal orders, and keep this new word for the
next step. For \(i<j\), once a bit on \(i\) precedes a bit on \(j\), this
persists. Its first such precedence required membership of the former and
absence of the latter. A reversal would force a later minus on \(i\) and
plus on \(j\). Thus every forward inversion goes from a larger index to a
smaller one. Identical final tuples cause no inversion.

Use the coordinate forms on \(\mathbb R^{k-1}\) for the old axes, and
\(u_j(z)=j\sum_{i<k}z_i\) for final index \(j\). In a forward incomparable
pair with distinct final tuples, some old true change is nonpositive.
Otherwise the affine witness is strictly positive throughout the face
opposite \(v_k\). If \(q_1\ne v_k\), extend the segment from \(v_k\)
through \(q_1\) to its endpoint on that face. From the first strict increase onward, every remaining
point lies between the point of increase and the endpoint. The affine
witness is positive at both, hence throughout this subsegment. If \(q_1=v_k\)
all final points coincide and the same conclusion holds. Thus no axis
could decrease. This would make the rounded pair comparable. An old coordinate
with a decrease or a tie therefore permits \(\sum_i z_i<0\) by choosing
its value sufficiently negative and all other values with the required
signs. This realizes the inversion inequalities. If the final tuples
coincide only the old signs matter. Reverse witnesses by negation. Apply
Lemma~\ref{lem:add-dimension}. The power is sharp for the class by
taking the \(k\) vertex lengths independent and all other lengths constant.
\end{proof}

In rank two all comparison points lie between two extreme vertices,
so this proves \(\mathrm S\). The case with no extra points follows
from the planar rectangular bound. This is also a consequence of
the one-sign-change estimate in \cite[Theorem~1.3]{two} and
\cite[Corollary~8.8]{mart}. In rank one the shapes form a chain, so maximal
cells in each grid are disjoint and give \(W_0\).

\section{Monotone supports in permutation dimension at most four}\label{sec:reduction}
To prove Theorem~\ref{main:B}(ii) we first bound a family with one
output for each pair of three parameters. A counting argument then
reduces all support lists of permutation dimension at most three to this
case or to simpler estimates. At permutation dimension four
the same argument leaves the eight sides of Theorem~\ref{main:D}.

Two outputs may have the same pair of
arguments without being the same function. We keep these cases distinct. We use finite
dyadic tests with all cells of each tested shape available. Write $F_R=|R|^{-1}\int_R f$
and take $f\geq 0$ constant on terminal cells. If several parameter
sites give the same rounded shape, fix one representative before choosing
a path for that shape. All its grid cells use the same path.

\subsection{Two estimates for finite tests}

Use the selection and summation of Section~\ref{sec:dyadic}. In a group with $A<F_R\leq 2A$ write
\[
 V=\sum_R |R|,\qquad h_0=\sum_R \mathbf 1_R,\qquad T=T_A.
\]

\begin{lemma}[One excluded pattern]\label{lem:excluded}
On $m\geq 2$ axes suppose some strict sign pattern with both signs never occurs as a
difference of depth vectors. Then $W_{m-2}$ holds with a constant depending only on $m$.
\end{lemma}

\begin{proof}
At an intersection, dyadic intervals are nested on each axis. A strict
containment gives a strict depth comparison, so the excluded signs give
a mixed forbidden pattern in the sense of \cite[Proposition~6.4]{mart},
reversing orientations if necessary. Apply that result with Lebesgue measure
to the tested cells and extend the input by zero off the top box.
Its factor $\log(e+t)$ is comparable to $1+\log^+t$.
\end{proof}

In particular $\mathrm S$ holds in rank $n-1$. A dependence among the homogeneous points
has coefficients summing to zero, with both signs present. Extend those signs
arbitrarily on the zero coefficients. No affine witness realizes the resulting strict
vector, since pairing it with the dependence would give a positive sum. The same
exclusion holds on rounded depths. Rank $n$ follows from the rectangular bound.

\begin{lemma}[Sections before a bit]\label{lem:pre-section}
For each tested depth vector choose a path to terminal depth adding one
bit per step. For each bit $e$, collect the shapes just before that bit
is added on all paths using it. Call this the section at $e$.
If the maxima over all cells of each section have uniform $W_d$, the
original test has $W_{d+1}$.
\end{lemma}

\begin{proof}
Work in one selected group. The sections here consist of shapes
along subdivision paths. The slices in \cite[Lemma~4.26]{mart}
are taken at a fixed spatial coordinate and the hypothesis there
controls moments of the overlap. Follow the path inside each $R$.
Write the two child means of a
parent $U$ as $F_U(1\pm\alpha_U)$, oriented consistently on every axis, with
$\alpha_U=0$ at zero mean. Split while steps remain, $A/8\leq F_U\leq 8A$ and the sum of
squared coefficients on strict ancestors is below one. Put $a_{Re}=\alpha_U$ on parents
split at bit $e$ and zero elsewhere. Then $\sum_e a_{Re}^2\leq 2$. Write $J_R=\int
f\sum_e a_{Re}^2$ and $J=\sum_R J_R$. If $P_Rf$ denotes the stopped means, orthogonality
of successive differences gives
\[
 \int_R |P_R f-F_R|^2=\sum_{U\ \mathrm{split}} |U|F_U^2\alpha_U^2\leq 8AJ_R.
\]
On leaves outside the band, $AF_U\leq |F_U-F_R|^2$, so their total
$f$-mass is at most $8J_R$. Leaves in the band meeting $\{f>8A\}$ in positive
measure cannot be terminal, since $f$ is constant on terminal atoms.
Thus $\sum_e a_{Re}^2\ge 1$ there and their mass is at most $J_R$.
Consequently $\int_{R\cap\{f>8A\}}f\leq 9J_R$.
Cauchy--Schwarz on $f\leq 8A$ and \eqref{eq:grid-selection} give
\[
 AV\leq 9J+C_n\Big(VA\int f\Big)^{1/2}.
\]

For $e=(i,j)$ let $\beta_e$ be the split coefficient of the $j$th bit of axis $i$ with
every other variable terminal, and put $g_e=\beta_e\mathbf 1_{\bigcup\{R:\,d_i(R)<j\}}$
for this group. More precisely, on a coordinate interval of depth $j-1$,
$\beta_e$ is the signed difference of the two child masses divided by their
sum with all other coordinates fixed, taken as zero if the sum vanishes.
On a parent $U\subseteq R$ split at $e$, the indicator is one and the interval
on axis $i$ has depth $j-1$. Integrating first in $x_i$ and then in the other
coordinates gives
$\int_U fg_e=\int_{U_+}f-\int_{U_-}f=\alpha_U\int_U f$,
where $U_\pm$ have means $F_U(1\pm\alpha_U)$. Thus
$J=\sum_{R,e}\int f a_{Re}g_e$.

Set $B_i=\sum_j g_{(i,j)}^2$ and $\Omega=\bigcup_R R$. On a line parallel to axis $i$ take the inclusion-maximal intervals $I$
among its nonempty intersections with the rectangles of this group.
Distinct such intervals are disjoint. At any point of $I$,
the active indices $j$ are precisely those above the depth of $I$ up to the
terminal depth, by dyadic nesting. Hence $B_i$ sums the squared split
coefficients along that path. On each $I$ one has
\[
 \int_I \sqrt f\, e^{B_i/8}\leq |I|\sqrt{\langle f\rangle_I},
\]
since $(\sqrt{1+u}+\sqrt{1-u})/2\le e^{-u^2/8}$ for $|u|\le1$,
as follows by squaring. Indeed, on a parent with mean $m$ the child means
are $m(1\pm\beta_e)$. Multiplying the average of their square roots by
$e^{\beta_e^2/8}$ gives at most $\sqrt m$. Iterating from the terminal
intervals up to $I$ proves the displayed estimate.
Sum over $I$ and integrate in the remaining coordinates.
Cauchy--Schwarz bounds the integrated sum of the right sides by
$(|\Omega|\int_\Omega f)^{1/2}$. Using $|\Omega|\le V$ and $f\leq A2^T$ gives
\[
 \int_\Omega f e^{(B_i-4(\log 2)T)/8}
 \leq \sqrt{A}\int_\Omega\sqrt f\,e^{B_i/8}
 \leq \Big(AV\int_\Omega f\Big)^{1/2}.
\]
When $B_i>(4\log 2+1)T$, $T^dB_i$ is bounded by a constant times that exponential.
Otherwise it is $O_d(T^{d+1})$. Consequently
\[
 \int fT^d\sum_e g_e^2
 \lesssim_{n,d}\int f T^{d+1}+\Big(AV\int f\Big)^{1/2}.
\]

Let $D_eu(x)$ be $A^{-1}$ times the maximum of
$\langle f|u|\rangle_U$ over all cells $U\ni x$ in the section at $e$
with $F_U=\langle f\rangle_U\le 8A$. Set it to zero if there is no such cell. At height $t$ discard $|u|\leq t/16$ and use $W_d$ at $At/2$ on the rest. Layer
integration gives
\[
 A\int(D_e u)^2
 \lesssim \int f|u|\int_0^{16|u|}\big(1+\log^+(2f|u|/(At))\big)^d\,dt\,dx
 \lesssim_d\int f|u|^2T^d
\]
by rescaling the inner integral to $(0,1)$. The implicit constant also depends on the
uniform section bound. On a parent $U$ split at $e$, the coefficient
$a_{Re}$ is constant and $F_U\le8A$. Hence
\[
 \left|\int_U f a_{Re}g_e\right|
 \le |a_{Re}|\,|U|\langle f|g_e|\rangle_U
 \le A\int_U |a_{Re}|D_e g_e .
\]
Sum over parents and apply Cauchy--Schwarz in $e$ for each $R$,
using $\sum_e a_{Re}^2\le2$. Summing over $R$, then using
\eqref{eq:grid-selection} and the preceding bound for $D_e$, gives
\[
 J\leq \sqrt{2} A\int h_0\Big(\sum_e(D_e g_e)^2\Big)^{1/2},
 \qquad J^2\lesssim AV\int fT^d\sum_e g_e^2.
\]
Set $X=AV$ and $Y=\int fT^{d+1}$. Since $\int f\le Y$, these estimates give
$X\lesssim J+\sqrt{XY}$ and $J^2\lesssim X(Y+\sqrt{XY})$. For $X>0$ this implies
$1\lesssim (Y/X)^{1/2}+(Y/X)^{1/4}$, hence $X\lesssim Y$ as required.
\end{proof}

\subsection{The triangle and operations on columns}

Normalize the top box to the unit cube. Join singleton outputs of
one parameter into a single display. Order their bits by the first
\emph{sampled} parameter depth at which each is revealed, respecting
generation order and appending unused bits. The prescribed sets are
nested, so each is a prefix of length equal to the sum of the
individual depths. The
resulting bijection of terminal atoms preserves every tested mean and the modular
integral, because the atoms have equal normalized measure. One may insert a missing
display at depth zero, or a missing output as a constant, with input constant on the
new unit interval.

To apply an estimate stated for real lengths to such a finite grid, relabel the
distinct sites of each displayed parameter by strictly ordered lengths in
$(2^{-j},2^{1-j})$ for display depth $j$, decreasing with true parameter depth.
This is possible even for ties of the rounded depths. On a nondisplay axis of
depth $l$, assign length $2^{-l}$. These assignments preserve coordinatewise
monotonicity and extend by preceding maxima with a positive lower default.
Each tested cell lies, up to null boundaries, in a box of the new family at
volume cost at most $2^n$. Extending the normalized input by zero and using
$\Phi_p(2^nt)\lesssim_{n,p}\Phi_p(t)$ transfers the bound back. We always
work with all cells of the chosen shapes, so no localization is lost in joining
or inserting axes.

The monomial example $(x,y,z,xy,xz,yz)$ appears in \cite[Section~2.1]{multi}.
The following estimate allows the three outputs to vary independently.

\begin{lemma}[Triangle]\label{lem:triangle}
For arbitrary positive coordinatewise nondecreasing $P,Q,L$ the family
\[
 (x,y,z,P(x,y),Q(x,z),L(y,z))
\]
satisfies $W_2$ with an absolute constant. Any of the three pair outputs
may be omitted.
\end{lemma}

\begin{proof}
We shall use $W_1$ for any ordered list of axes with at most one
change of strict sign in every depth comparison, ignoring zeros.
Indeed, apply \cite[Theorem~1.3]{two} or \cite[Corollary~8.8]{mart} to
the exact lengths $2^{-j}$ at depth $j$. This reverses all strict
signs without changing their number of alternations. The tested cells
are translates of these boxes up to null boundaries. With at most two
axes the ordinary rectangular bound suffices.

Index the sites in each of the three parameters separately by increasing true
depth, with indices $x,y,z$. Denote the rounded depths by $X,Y,Z,P(x,y),Q(x,z),L(y,z)$. Supply any missing pairs with constants. Extend
the monotone tables to the product of the finite site lists and clip to the finite
window. From each chosen site, keep $y,z$ fixed and advance $x$ through the
remaining sites. At each site update $X,P,Q$ in that order, one bit at a
time. Append a last site with these three coordinates terminal, then complete the other
coordinates in fixed order.

For a fixed bit and fixed $y,z$, every path adding it during the
sweep does so at the first site reaching it on the whole $x$ list.
Indeed, the depth is nondecreasing and starts below the threshold.
This site is strictly after the start, so it has a predecessor even
when it is the appended site. At an $X$-bit this site
is fixed. Before the bit, $P,Q$ are at the preceding site and are singleton functions of
$y,z$, respectively. Together with $Y,L,Z$ they admit the one-change order with the $y$
copies first, then $L$, then the $z$ copies. At a $P$-bit the site $x_*(y)$ is
nonincreasing in $y$. Indeed, if a site reaches the bit for $y$ then it also reaches it for
every larger $y$. Thus $X$ is nonincreasing in $y$ and $Q$, at the preceding site,
is nonincreasing in $y$ and nondecreasing in $z$. Use the order
\[
 Y,\quad L,\quad Z,\quad Q,\quad X.
\]
When $y$ increases and $z$ increases weakly, the first three differences are nonnegative
and $X$ is nonincreasing, leaving only the sign of $Q$ unrestricted.
When $y$ increases and $z$ decreases, the last three differences are
nonpositive, leaving only the sign of $L$ unrestricted. At a tie of $y$ only the monotone dependence on $z$ remains. At a $Q$-bit
interchange $y,z$ and $P,Q$, now using $P$ at the current site, so that
the order is $Z,L,Y,P,X$. These monotonicities persist at the appended
site because all three updated axes there are terminal. In the completion steps
only a sublist of $Y,L,Z$ varies. In all cases the axis of the bit in question
has the fixed depth one less than its generation and can be omitted by averaging
and Jensen's inequality. Thus every section has $W_1$, and Lemma~\ref{lem:pre-section} concludes
the proof.
\end{proof}

\subsection{The reduction}

\begin{theorem}\label{thm:reduction}
$\mathrm Z$ holds through $R(H)=3$. Its validity through $R(H)=4$ is equivalent to a
uniform $W_3$ bound for
\[
 (A,B,C,D,F(A,B,C),P(A,D),Q(B,D),S(C,D))
\]
with arbitrary positive coordinatewise nondecreasing functions.
\end{theorem}

\begin{proof}
Call $A,B,C$ the leaves and $P,Q,S$ their respective links to $D$.
The list has $R=4$. The four displays give the lower bound. In the
signed-group formula a group of size $l$ frees at most $l-1$ outputs by opposite
signs. Without $D$ it can free only the triple, which takes at least two vertices. With
$D$, freeing every available link forces all leaves of that group to have the same sign,
precluding the triple. Matching adds at most one per group.

For sufficiency induct on the number of outputs, allowing any
number of parameters. Put $R=R(H)\le4$. If $n=R$ the rectangular
bound suffices, covering in particular $n=1$. Only for $R=4$ do we
assume the eight-side estimate. Discard unused parameters. Let $N(U)$
be the outputs meeting a parameter set $U$. If some nonempty $U$ has $|N(U)|\leq |U|$,
take it minimal. Then $|N(U)|=|U|$ by minimality after deleting one vertex, or by use of
the vertex for a singleton. Hall's theorem matches $U$ onto $N(U)$. The outputs outside
$N(U)$ do not use $U$, so their permutation dimension plus $|U|$ is at most $R$ by
prescribing the matched outputs independently. Apply induction to the outside list and
free the matched axes, using the product estimate after Lemma~\ref{lem:add-dimension}. If the
outside list has permutation dimension $r_0>0$, the resulting power is
$r_0-1+|U|\le R-1$. With no outside outputs the ordinary rectangular bound
suffices. We may therefore assume
\[
 |N(U)|\geq |U|+1\qquad (U\ne\varnothing).
\]
Hall's theorem then matches all $h$ parameters, so $h\leq R$.

\smallskip\noindent
\emph{At most three parameters.}
Let $s$ count the distinct singleton supports and $q$ the
nonsingleton outputs. If $q=0$, joining leaves $s=R$ axes, and the rectangular
bound suffices. Suppose $q>0$. If all nonsingleton
supports contain a common pair, give that pair opposite signs in one group. For $s\leq
1$ this gives $R\geq q+s$ (include the singleton vertex in the group if necessary), so
joining suffices. For $s\geq 2$, suppose we can choose two singleton
positions and a common pair with an endpoint outside those positions.
Exactly one of the two positions belongs to the pair, since $h\le3$.
Match that singleton to the pair group and the other to its own group. This gives
$R\geq q+2$. Keep one nonsingleton and all displays, inserting any missing displays. The
pattern increasing all displays and decreasing that output is impossible, so Lemma~\ref{lem:excluded}
gives $W_{h-1}$. Freeing the other $q-1$ axes proves the claim since $h\leq 3$.
Otherwise there are exactly two singleton positions and some exact pair joining them (if
all supports were triples any pair would work). Keep that exact pair and the two
displays, apply the same lemma for $W_1$ and free the other $q-1$ outputs. Here $R\geq
q+1$ by the opposite pair.

In the other case there are three parameters and at least two exact pair types. Let
their three multiplicities be $a\geq b\geq c$, with $b\geq 1$, and let $t$ count
triples. A single group separating the common vertex of the two largest pair types from
the other vertices frees $a+b+t$ outputs. If $s+c=0$ this is every output, and the full
rectangular bound finishes this case. Otherwise one more is matched, so $a+b+t+1\leq
R\leq 4$. In particular $c\leq 1$. Retain one copy of each occupied pair type and use
Lemma~\ref{lem:triangle} after supplying displays. Freeing $a+b+t-2$ outputs gives $W_{a+b+t}$.

\smallskip\noindent
\emph{Four parameters, a repeated pair.}
Here $R=4$ and $n\geq 5$. Suppose $E,F$ both contain $u,v$ and write $x,y$ for the other
two parameters. Merge $u,v$ into one vertex adjacent to the union of their neighbours,
then delete $E,F$. A matching of the three vertices to
remaining outputs would give five universal orders. Indeed, give $u,v$
opposite signs in one group and $x,y$ their own groups. The two deleted
outputs are free, and each matched output is either free or served by
its assigned group. Thus a nonempty set is deficient. A set of $l$ vertices containing
the merged one came from $l+1$ vertices with at least $l+2$ neighbours, so
it still has at least $l$ neighbours after deletion. A deficient set $U$ lies
in $\{x,y\}$, and loses both deleted outputs, since it had at least
$|U|+1$ neighbours and now has at most $|U|-1$.

A singleton deficiency, say at $x$, gives $N(\{x\})=\{E,F\}$. Repeat the argument for
the common pair $u,x$. The deficient set $U'\subseteq\{v,y\}$ has exactly $|U'|+1$
original neighbours, including both $E,F$. Adding $x$ gives no new neighbour,
contradicting $|N(U'\cup\{x\})|\ge |U'|+2$. Thus for every repeated pair and two outputs containing it,
\[
 N(\{x,y\})=\{E,F,G\}
\]
for a third output $G$ containing both $x,y$. Indeed each singleton still has a
neighbour after deletion, and only one remaining output meets the pair.

If $E,F$ shared a third parameter $x$, apply this identity to all three pairs in
$\{u,v,x\}$. The complements all contain $y$, which meets an output besides
$E,F$ by the no-deficiency conclusion. This fixes the same third neighbour
for all three complements. Their union is the whole parameter set,
contradicting $n\geq 5$. Hence the supports of
$E,F$ are, up to interchange, $uvx,uvy$, with juxtaposition denoting a set. No further
output on $uv$ alone is possible, since applying the identity to that output and $E$
would require both to meet $\{x,y\}$. All outputs outside $E,F,G$ are therefore
singleton copies of $u,v$. If $G$ contains $u$, applying the identity to $u,x$ in $E,G$
shows that only copies of $u$ remain, since $v,y$ already meet $E,F,G$. Joining leaves
at most four axes. The case of $v$ is symmetric. Otherwise $G$ uses just $x,y$. On
$(u,v,E,F,G)$ the strict signs $(+,+,-,-,+)$ are impossible, since the first four force
decreases of both $x,y$. After joining and inserting displays Lemma~\ref{lem:excluded} gives $W_3$.

\smallskip\noindent
\emph{Four parameters, no repeated pair.}
A support of size four leaves only singleton outputs besides itself, so use Lemma~\ref{lem:excluded} on
the four displays and that output. With a triple $ABC$ all other nonsingletons are among
$AD,BD,CD$, as desired. Otherwise the pairs form a simple graph. A four-cycle would free
four outputs by alternating signs. Any fifth output is either free as well
or can be matched to this group, contradicting $R=4$. In its
absence there is a vertex $D$ whose deletion leaves at most one edge. Indeed in a forest
use a vertex of largest degree, and a triangle can have at most one additional edge,
whose triangle endpoint can be used. The remaining edge may be read by $F$ ignoring its
third argument. After joining or inserting displays this gives a subfamily of the stated
test.
\end{proof}

This proves Theorem~\ref{main:B}(ii) and the first equivalence of
Theorem~\ref{main:D}. We next examine the triangle in more detail.

\subsection{The triangle and earlier endpoint estimates}\label{sec:separate}

Write $\mathcal T$ for the family
\[
        (x,y,z,P(x,y),Q(x,z),L(y,z))
\]
of Lemma~\ref{lem:triangle}. A set of side vectors \emph{excludes a pattern}
on a set of columns if some prescribed list of strict signs on those
columns never occurs as the difference of two rows.

\paragraph{The strong estimate.}
Every four columns of $\mathcal T$ exclude a pattern. If they include
two displays and their pair output, increasing the displays cannot
decrease that output. Up to relabelling, two cases remain. On
$(x,y,Q,L)$ the signs $(+,-,-,+)$ would require $z$ both to decrease
and to increase. On $(x,P,Q,L)$ the signs $(+,-,-,+)$ force both
$y$ and $z$ to decrease, contrary to the increase of $L$. Hence
\cite[Corollary~8.6]{mart} gives
$\|M_{\mathcal T}\|_{L^p\to L^p}\lesssim(p')^3$ for $1<p<\infty$,
and Lemma~\ref{lem:triangle} gives the endpoint $W_2$.
The exclusions persist for nondecreasing singleton maps on the first
three axes, since a strict output change forces the same strict input
change. Thus no four columns are universal. The three displays are
universal, so this support list has $R(H)=3$.

\paragraph{Three classes of comparison families.}
A family $\mathcal F\subset(0,\infty)^6$ \emph{covers} $\ell$
\emph{within a factor $K$}, $K\ge1$, if it contains a vector $s'$
such that $K^{-1}\ell_i\le s'_i\le K\ell_i$ for all $i$. Concentric
enlargement to the lengths $Ks'$ then costs at most $K^{12}$ in
volume. Since dilation preserves the weak constant, a finite cover
by families satisfying $W_2$ would give $W_2$ for the original family.

Allow an arbitrary permutation of the six columns in each family.
Within a family the roles of the columns, the functions and the
coefficients are fixed. We consider the following classes.
\begin{enumerate}[label=(\alph*)]
\item There is a fixed column whose deletion leaves a projection
excluding a pattern on every triple of the five remaining columns.
The excluded pattern may depend on the triple.
\item The six coordinates are
\[
  \big(f_1(\beta_1\cdot t),\ldots,f_6(\beta_6\cdot t)\big),
  \qquad t\in E\subseteq\R^3,\qquad \beta_i\in\R^3.
\]
Each $f_i$ is positive and nondecreasing. The same parameter $t$
is used in all six coordinates of a row.
\item Three coordinates are inputs $s_1,s_2,s_3$. The others are
$g_j(c_j)$, $1\le j\le3$, where
\[
 c_1=\phi(s_1,s_2,s_3),\qquad c_2=\chi_2(c_1,s_3),\qquad
 c_3=\chi_3(c_2,s_3).
\]
All functions $\phi,\chi_j,g_j$ are positive and nondecreasing in
each argument.
\end{enumerate}

Class (a) includes the families in \cite[Corollary~8.7]{mart}
at power two. The two cases of \cite[Theorem~8.9]{mart} with three
free sides are included in (b) and (c), respectively. For the first
case take $t=\log s$ componentwise. More generally, if the dyadic
generations have the form $a_i=F_i(\beta_i\cdot t)$ with $F_i$
nondecreasing as in \cite[Lemma~7.7]{mart} for three parameters,
then $2^{-a_i}$ has the form in (b) by using
$-\beta_i$ and the nondecreasing function $u\mapsto2^{-F_i(-u)}$.
We impose no common direction condition on the $\beta_i$ and make
no assertion of $W_2$ for the whole enlarged class (b).

\begin{proposition}[Separation of the analytic triangle]\label{prop:separation}
Let $\mathcal T_\psi$ be the triangle obtained from
Lemma~\ref{lem:embedding} with the first three sides designated as displays.
For every $\rho>0$, $K\ge1$ and integer $m\ge1$ there are $27^m$
distinct vectors in $\mathcal T_\psi^{<\rho}$ of which any one family
in (a)--(c) covers at most $26^m$ within a factor $K$.
Every cover therefore requires at least $(27/26)^m$ families,
even when the three classes are mixed. The same lower bound holds
for the total weight of a fractional cover.
\end{proposition}

\begin{proof}
\emph{A grid at small scales.}
Use the 27 triples $(i,j,k)\in\{1,2,3\}^3$ as letters and set
\begin{equation}\label{eq:obstruction-table}
\begin{gathered}
 U(i,j,k)=(X_i,Y_j,Z_k,M_{ij},M_{ik},M_{jk}),\\
 X=(1,2,3),\quad Y=(1,2,4),\quad Z=(1,2,5),\qquad
 M=\begin{pmatrix}1&2&6\\3&5&7\\4&8&15\end{pmatrix}.
\end{gathered}
\end{equation}
Choose an integer $B>2K^2$. For every word $\sigma$ of length $2m$
form the rational side vector
\[
 y(\sigma)=B^{\,\sum_{r=1}^{2m}32^{\,2m-r}U(\sigma_r)}
 \qquad\text{coordinatewise}.
\]
In each column the first unequal digit decides the comparison.
Indeed, after division by the place value of that digit, its gap is
at least one and the remaining difference has modulus at most
$14\sum_{q\ge1}32^{-q}=14/31$.
The first three coordinates form a full product grid of parameter
sites, ordered lexicographically in each index word. Increasing one
index word while holding the others fixed increases each incident
pair column, since $M$ is strictly increasing along rows and columns.
Each pair column depends only on its two index words. Thus we have
a finite rational table on the prescribed supports.

Apply Lemma~\ref{lem:embedding} to the entire grid with $\varepsilon=1$.
It gives a single positive diagonal map $T$ and vectors
$\ell(\sigma)\in\mathcal T_\psi^{<\rho}$ satisfying
\[
 Ty(\sigma)\le\ell(\sigma)\le2Ty(\sigma),
\]
with equality on the displays in the lower bound.
All exponents of $B$ are integers. If $y_i(\sigma)>y_i(\sigma')$
and $s'(\sigma),s'(\sigma')$ are any covering vectors, then
\begin{equation}\label{eq:cover-gap}
 \frac{s'_i(\sigma)}{s'_i(\sigma')}
 \ge \frac{y_i(\sigma)}{2K^2y_i(\sigma')}
 \ge \frac{B}{2K^2}>1 .
\end{equation}
Thus the strict orders of the grid survive both approximations.

\emph{Two letters per block.}
Write $ij$ for $(i,j)$ and put
$E_+=\{21,32,13\}$ and $E_-=\{12,23,31\}$.
Keep only words made up of $m$ blocks of the form
\[
 \big((i,j,k),(h,h,1)\big),\qquad
 h=h(i,j)=
 \begin{cases}
 1 & ij\in E_+,\\
 3 & ij\in E_-,\\
 2 & i=j .
 \end{cases}
\]
There are $27^m$ such words and their exact displays distinguish them.
Fix a prefix of fewer than $m$ complete blocks. Suppose one family
covers at least one word for each of the 27 possible next blocks.
Choose one such word per block and a covering vector for it. Label
the resulting 27 rows by the first letter $(i,j,k)$ of that block.

By \eqref{eq:cover-gap}, the first letter preserves every strict
comparison in \eqref{eq:obstruction-table}. The second letter breaks
two kinds of ties. Between a row with $ij\in E_+$ and a row with
$i'j'\in E_-$, the former has strictly smaller first display if
$i=i'$ and strictly smaller second display if $j=j'$. These comparisons
hold for all choices of $k,k'$ and of the suffixes.

\emph{Class (b).}
Already the first four columns rule out this class.
Let $x,y,z,p$ denote the four linear forms underlying $X,Y,Z,M_{ij}$,
respectively. A strict comparison of covering coordinates forces the
same strict comparison of the forms, by monotonicity of the outer
functions. The differences of the triples $(x,y,z)$ on the 27 rows
meet all eight open orthants. A nonzero linear relation would exclude
any orthant matching the signs of its nonzero coefficients.
Consequently $x,y,z$ form a basis of the dual of $\R^3$ and
\[
                    p=ax+by+cz
\]
for some fixed $a,b,c\in\R$.

For all the comparisons in this case fix the third indices
$(k_+,k_-)=(1,3)$ if $c\ge0$ and $(k_+,k_-)=(3,1)$ if $c<0$.
Use $k_+$ on the left and $k_-$ on the right.
Write $\Delta$ for left minus right. Then $c\,\Delta z\le0$.
The comparison $M_{22}>M_{11}$ gives $\Delta p>0$ with
$\Delta x,\Delta y>0$, so at least one of $a,b$ is positive.
If $a>0$, then $M_{13}>M_{31}$ forces $b>0$, since
$\Delta x<0<\Delta y$. If $b>0$, then $M_{21}>M_{12}$ similarly
forces $a>0$. Hence both coefficients are positive.

Now sum the differences for
\[
 M_{21}>M_{12},\qquad M_{32}>M_{23},\qquad M_{13}>M_{31}.
\]
Denote the values of $x,y$ by $x_{ij},y_{ij}$ on row $(i,j,k_+)$
for $ij\in E_+$ and $(i,j,k_-)$ for $ij\in E_-$. The same six
representatives are used in both sums. Each first index appears
once on each side, as does each second
index. Matching by first index for $x$ and by second index for $y$,
the second letters give
\begin{align*}
 \sum\Delta x&=(x_{21}-x_{23})+(x_{32}-x_{31})+(x_{13}-x_{12})<0,\\
 \sum\Delta y&=(y_{21}-y_{31})+(y_{32}-y_{12})+(y_{13}-y_{23})<0 .
\end{align*}
All three differences of $p$ are positive, yet
\[
 \sum\Delta p=a\sum\Delta x+b\sum\Delta y+c\sum\Delta z<0 .
\]
This is the required contradiction.

\emph{Class (a).}
Deleting a pair column leaves $X,Y,Z$, with all eight strict sign
patterns. Deleting $X$ leaves $Y,Z,M_{ij}$. The comparisons
$M_{11}<M_{12}$ and $M_{31}>M_{12}$ and their reversals give all four
patterns on $Y,M_{ij}$, and $Z$ varies independently.
Deleting $Y$ leaves $X,Z,M_{ij}$, for which we use $M_{11}<M_{21}$
and $M_{13}>M_{21}$. Deleting $Z$ works in the same way with
$X,Y,M_{ik}$. Thus every deletion leaves a triple with all patterns.

\emph{Class (c).}
If an original display is missing from the inputs, decrease its index
from 2 to 1 and increase the other two indices from 1 to 3.
Each incident pair column increases, by $M_{13}>M_{21}$ if the
decreased index comes first and by $M_{31}>M_{12}$ if it comes second.
All five other columns increase strictly, contradicting monotonicity
of the missing display as an output. Thus the three displays are the inputs.

Of the two pair outputs involving the common input $s_3$, consider
their order in the recursion. Increase the index of $s_3$ from 1 to 2,
hold the other index of the earlier output at 1 and decrease the other
index of the later output from 3 to 1. The earlier output increases
strictly and the later one decreases strictly, the latter by the same
two matrix inequalities read in reverse. The earlier increase forces
an increase of the corresponding internal value $c_j$, even if $g_j$
has plateaux. Since $s_3$ also increases, every subsequent internal
value is nondecreasing along this comparison. The later decrease is
impossible.

\emph{Counting the covered words.}
After every prefix at most 26 next blocks can occur among the words
covered by a single family. Induction on the number of blocks gives
at most $26^m$ covered words. For nonnegative weights $w_j$ such that
the families covering each word have total weight at least one,
summing over the words gives $27^m\le26^m\sum_j w_j$.
\end{proof}

The obstruction persists under rounding the lengths up to powers of
two. Start with cutoff $\rho/2$ and factor $2K$. Rounding increases
each length by a factor of at most two, so the rounded vectors still
have norm below $\rho$. They remain distinct because differing display
values have ratio at least $B>2$ in the increasing direction.
A $K$-cover of the rounded vectors gives a $2K$-cover of the original
ones.

The proposition concerns direct covers and leaves open other ways
to choose paths in \cite[Theorem~7.1]{mart}. Its lower bound is on
the cost of a cover. The maximal operator itself satisfies $W_2$
by Lemma~\ref{lem:triangle}.

\section{Sharp differentiation and Oniani's question}\label{sec:differentiation}
\subsection{From weak estimates to differentiation}
The upper bound for a given support list implies a differentiation
criterion. We record the approximation argument once for use both in
low permutation dimension and for C\'ordoba-type bases in every dimension.

\begin{lemma}\label{lem:approximation}
Suppose $\base_\Lambda$ contains arbitrarily small rectangles and
$M_\Lambda$ satisfies $W_p$ with constant $C$. If $\gamma\in\Gamma$ and
$\liminf_{t\to\infty}\gamma(t)/\Phi_p(t)>0$, then $\base_\Lambda$
differentiates $\gamma(L)$.
\end{lemma}
\begin{proof}
For $f\in\Phi_p(L)$
and fixed $a>0$ we claim that $\int\Phi_p(|f-g|/a)$ can be made arbitrarily
small with $g\in C_c(\R^n)$. Indeed, $\Phi_p(ct)\lesssim_{p,c}\Phi_p(t)$
for each $c>0$. For $h_L=f\ind_{\{|x|\le L,\ |f|\le L\}}$, dominated
convergence gives
\[
 \lim_{L\to\infty}\int_{\R^n}\Phi_p(2|f-h_L|/a)=0 .
\]
For fixed $L$, convolution of $h_L$ with a nonnegative, compactly supported
smooth approximate identity gives functions $g$ bounded by $L$ converging
to $h_L$ in $L^1$. On $0\le u\le 2L$ we have
$\Phi_p(2u/a)\lesssim_{a,L,p}u$. The claim follows by convexity of $\Phi_p$,
applied to the two errors $2|f-h_L|/a$ and $2|h_L-g|/a$.

The averages of $g$ tend to $g(x)$ at every point. Hence the set where
the upper limit of $|\avgR{Q}{f}-f(x)|$ as $Q\ni x$ shrinks exceeds $2a$
is contained in
\[
 \{M_\Lambda(f-g)>a\}\ \cup\ \{|f-g|>a\}.
\]
By $W_p$ and $\Phi_p(1)=1$ its outer measure is at most
$(C+1)\int\Phi_p(|f-g|/a)$, hence zero. Let $a$ decrease to zero
through a sequence.

By hypothesis $\Phi_p(t)\lesssim_{p,\gamma}
\gamma(t)$ for all sufficiently large $t$. For $f\in\gamma(L)$ this
puts $f\ind_{(-j,j)^n}$ in $\Phi_p(L)$ for each integer $j\ge1$, since
the contribution from bounded values is finite on the cube. Apply the
preceding result to these countably many truncations. At every interior
point of a cube, all sufficiently small rectangles through the point stay
in that cube, which proves the assertion.
\end{proof}

\begin{corollary}[Differentiation for prescribed supports]\label{cor:prescribed}
For any fixed $H$ with $r=R(H)\leq3$, restrict attention to systems admitting
arbitrarily small rectangles. All these bases differentiate $\gamma(L)$,
$\gamma\in\Gamma$, exactly when
\[
 \liminf_{t\to\infty}\frac{\gamma(t)}{t(\log t)^{r-1}}>0.
\]
\end{corollary}
\begin{proof}
Apply Theorem~\ref{main:B}(ii) and Lemma~\ref{lem:approximation} for
sufficiency. If $r\ge2$, Corollary~\ref{lem:divergence} gives necessity
for the single system of Theorem~\ref{main:A}, which has arbitrarily
small rectangles by \eqref{eq:small-table}. For $r=1$ the condition
is part of the definition of $\Gamma$.
\end{proof}

\subsection{The C\'ordoba-type specialization}\label{sec:cordoba-proof}
\begin{proof}[Proof of Theorem~\ref{main:C}]
\emph{Permutation dimension.}
Use $h=k$, $S_i=\{i\}$ for $1\le i\le k$, and $S_i=[k]$ for $k<i\le n$.
Designate the first $k$ columns as displays. We claim that $R(H)=n-1$.
Indeed, even if the singleton maps are allowed to be arbitrary nondecreasing
functions, a strict increase in all their values forces all parameters
to increase. A decrease in a dependent column is then impossible.
Conversely, prescribe arbitrary orders on $I=[n]\setminus\{2\}$.
Give each parameter other than $2$ its prescribed ranks and give
parameter $2$ the reverse ranks of parameter $1$. The resulting tuples are pairwise
incomparable in the coordinatewise order. Arbitrary positive ranks on them
therefore extend to nondecreasing functions for all the dependent columns
by assigning to column $j>k$ the function
\[
 t\longmapsto \max\big(\{\min(1,t_1,\ldots,t_k)\}
          \cup\{\pi_j(u):x^u\le t\}\big),
\]
where $x^u$ are the sampled sites and $\pi_j(u)$ the prescribed integer
ranks. The first term preserves these ranks and tends to zero along
the diagonal. For small enough diagonal
arguments no sampled site is dominated, so the extended sides shrink
as required. Thus $I$ is universal.

\emph{Upper estimate in every dimension.}
The exponent predicted by $R(H)$ is therefore $n-2$. To obtain it
also when $R(H)>3$, retain just one of the dependent sides.
Put $p=n-2$. After a permutation of coordinates, $\Lambda_\psi$ lies in
the family with side vectors
\[
 (t_1,\ldots,t_k,u_1,\ldots,u_{n-k-1},\psi_1(t)),
 \qquad t_i,u_j>0 .
\]
There are no $u$ variables when $k=n-1$. The last side is nondecreasing
in all $n-1$ free variables, since it is constant in the added variables.
By \cite[Theorem A]{mart} the larger family satisfies $W_p$ uniformly in
the function, using $\log(e+t)\asymp 1+\lplus t$. Pointwise domination
gives the same estimate for $M_{\Lambda_\psi}$. This maximal estimate
uses no shrinking assumption on the dependent sides.
Lemma~\ref{lem:approximation} proves the sufficient condition in (i).

\emph{Sharpness for one fixed basis.}
Use the system of Theorem~\ref{main:A} with the indicated displays.
The boundary condition implies that all dependent sides tend to zero
along the diagonal as $t\to0$. The rearrangement result in
Section~\ref{sec:resonance}, with $r=n-1$, gives (ii).
Since $\Phi_{n-2}(t)\sim t(\log t)^{n-2}$ at infinity,
Corollary~\ref{lem:divergence} gives (iii) for the same system. Such a
function is finite almost everywhere, so (iii) proves necessity in (i).
\end{proof}

\subsection{Relation to Oniani's monotone construction}\label{sec:earlier-grid}
We record how the power $n-2$ can also be recovered from the grid used in
\cite[proof of Theorem~3.1]{oniani}. For $2\le k\le n-2$ work first in
dimension $d=n-k+2$ with two free parameters $s,t$. Prescribe the first
two sides as $s$ and $t^\uparrow=2^{\lceil\log_2t\rceil}$. By
\cite[Lemma~4.2 and (5.1)--(5.9)]{oniani}, the $d-2$ remaining monotone
sides can be chosen once so that, after omitting $s$, the other $d-1$
coordinates contain a full product of $p+1$ increasing dyadic lengths
per axis for every sufficiently large integer $p$. The maximal lengths
and associated values of $s$ tend uniformly to zero. Indeed the
antichain in each layer maps onto the whole lattice, and the separation
of successive layers preserves all those values under monotone extension.

Adjoin $k-2$ independent free sides, ignored by the dependent functions.
Choose $p+1$ increasing dyadic lengths below $2^{-p}$ on each new axis.
The resulting $(n-1)$-dimensional grid meets all $\binom{p-1}{n-2}$
diagonal cells with positive indices summing to $p$. By
\cite[Lemma~3]{hos}, in the formulation of \cite[Theorem~4.1]{oniani},
the family of translates of the grid shapes admits a bounded measurable
set $E_p$ of positive measure for which
\[
 |\{M_{\rm grid}\ind_{E_p}\ge 2^{-p}\}|
       \ge c_n 2^p p^{n-2}|E_p|.
\]
Here $M_{\rm grid}$ acts in the $n-1$ retained coordinates. The equality
of the open and closed maximal functions noted in the introduction
applies also to this finite list of shapes.
To restore $s$, multiply the test set by an interval longer than every
associated $s$ in that layer, with length tending to zero. Through any
interior point of this interval one can fit the matching interval of
length $s$ inside it. Taking the supremum over the grid translates shows that the full
maximal function on the product is at least the grid maximal function.
This argument does not require attainment of the supremum. The same
lower bound for the measure ratio follows, with the diameters of all
the witnessing rectangles tending uniformly to zero.

Replacing $t^\uparrow$ by $t$ preserves the differentiated classes,
since the two bases have the same dyadic counterpart
\cite[Lemma~4.4]{oniani}. If the resulting basis differentiates
$\gamma(L)$, Peral's criterion \cite{peral} for the rounded basis at
some fixed truncation, applied at height $2^{-p-1}$, forces
$\gamma(C2^{p+1})\gtrsim 2^p p^{n-2}$ for every sufficiently large $p$,
with $C>0$ independent of $p$. For $C2^{p+1}\le t<C2^{p+2}$ we have
$t(\log t)^{n-2}\lesssim_{C,n}2^pp^{n-2}$. Monotonicity of $\gamma$
therefore gives the positive lower limit
in Theorem~\ref{main:C}. This argument explains the exponent for general monotone
sides. The analytic realization of Theorem~\ref{main:A} gives the additional
regularity, the equality of constants and the local tests used above.

\section{Equivalent tests for the eight-dimensional problem}\label{sec:equivalence}
For general monotone dependencies the first unresolved case is
$R(H)=4$. Theorem~\ref{thm:reduction} reduces this case to one support list.
We now compare it with the Soria problem and prove the remaining
assertions of Theorem~\ref{main:D}.

\subsection{The tetrahedral configuration}
Place the leaves $A,B,C$ at the vertices of one face of a
tetrahedron and $D$ at the opposite vertex.
\begin{proposition}\label{prop:8sign}
For all monotone choices of the outputs, the eight sides
\begin{equation}\label{eq:eight-signs}
 (A,B,C,D,F(A,B,C),P(A,D),Q(B,D),S(C,D))
\end{equation}
satisfy the sign hypothesis for the following eight points. Use four
tetrahedron vertices, the barycentre of the face \(ABC\) and the midpoints
of the three edges to \(D\). In particular \(\mathrm S\) for this one
configuration gives \(W_3\) for the whole list.
\end{proposition}

\begin{proof}
Write \(a,b,c,d\) for the values of the witness at the vertices, using
signs of changes of lengths. Suppose \(D\) increases and set \(d=1\).
For a decreasing leaf, say \(A\), choose \(a<0\) on the required side of
\(-1\) if the link changes strictly, arbitrarily negative or between
\(-1\) and zero as appropriate. A stationary leaf can take value zero.
For an increasing leaf every positive choice works on its link. If \(F\)
decreases, there is a negative leaf, so choose all positive values small.
If \(F\) increases, there is a positive leaf and it can dominate. This
realizes the sign of \(a+b+c\) whenever prescribed. For tied \(D\) use
\(d=0\) and choose the magnitudes by the same argument, since each link
then follows its leaf. Reverse a decreasing \(D\) pair. The required
affine function is uniquely determined by these vertex values.
\end{proof}

The converse in Theorem~\ref{thm:eight-equivalence} requires a restriction on ties. For
example, two rows can have \(A\) increasing, \(D\) tied and \(P\) decreasing
while \(B,C,F,Q,S\) stay fixed. The choices \(a=1,d=-2,b=c=0\) witness
the strict signs but violate monotonicity of \(P\) at fixed \(D\). Thus
the specific common sign configuration includes extra tables.

\subsection{From four monotone parameters to one planar configuration}

The eight-side test in \eqref{eq:eight-signs} admits a reduction in comparison rank. The
following statement uses $\mathrm S$ only for one configuration in the plane, with seven
sides.

\begin{proposition}[Planar sufficient condition]\label{prop:planar}
Consider the seven homogeneous evaluation forms in three variables $a,b,c$ given by
\begin{equation}\label{eq:planar-forms}
 a,\quad d=-a+\varepsilon(b+c),\quad b,\quad c,\quad b+d,\quad c+d,\quad a+b+c.
\end{equation}
Fix $0<\varepsilon\le 1/32$. Divide each form by its value at
$(a,b,c)=(\varepsilon,1,1)$ to obtain affine comparison points in a common plane.
$\mathrm S$ at these points implies $\mathrm Z$ for all lists with $R(H)\leq 4$.
\end{proposition}

\begin{proof}
It suffices to consider \eqref{eq:eight-signs} on finite grids. Use increasing true depths and the
rounded, nondecreasing depth tables on their product after extending by lower maxima and
clipping at the terminal depths. At fixed $A,B,C$ move the fourth parameter $D$ from the
starting site successively up its finite list. At each new site update the fourth
display and its three incident outputs $P,Q,S$ in that order, one bit at a time. Append
a last sentinel making all four terminal. Complete the other axes in fixed order. By
Lemma~\ref{lem:pre-section} it suffices to prove $W_2$ uniformly on the
sections just before each bit. Consider only paths adding that bit.
Its axis has fixed depth one less than its generation and can be averaged
out by Jensen's inequality. During the sweep each first hitting site is
strictly after the starting site, so its predecessor exists.

At a bit of the fourth display the first site reaching it is fixed.
The three incident outputs are at the previous site and hence are
monotone copies of the other three parameters. After joining the
singleton copies, each joined depth is the sum of the depths of
its copies. Strict increases of all three sums force strict increases
of all three true parameter depths. The triple cannot
then decrease. Lemma~\ref{lem:excluded} gives $W_2$. During the final
completion the four swept depths are terminal and the bit axis is
fixed. At most three axes vary, so the rectangular bound gives $W_2$.

At a bit on the link $P(A,D)$, the first index of $D$ reaching that bit is a
nonincreasing function of $A$. Its predecessor is also nonincreasing wherever needed.
This index is independent of the starting $D$ for paths requiring the bit, since the
initial depth was smaller. The same argument applies to the other two links after
permutation, with each of the other updated coordinates taken either at the current site
or its predecessor according to the fixed update order. Thus, dropping the fixed bit
axis, it suffices to treat the depth pattern
\[
 A,\quad D_0(A),\quad B,\quad C,\quad P_1(A,B),\quad P_2(A,C),\quad F(A,B,C).
\]
Here the letters $A,B,C$ stand for true parameter depths, possibly rounded on the
displays. The functions $D_0,P_1,P_2$ are nonincreasing in $A$, the last two are
nondecreasing in their second argument and $F$ is nondecreasing in all three. Clipping
at terminal values preserves these rules.

We give witnesses for all required strict signs, starting at
$\varepsilon=0$. If $A$ increases, take $a=1$. Choose $b$ by the rule
\[
 b=\begin{cases}
     2      & B\text{ increases and }P_1\text{ increases},\\
     1/2    & B\text{ increases and }P_1\text{ does not increase},\\
     0      & B\text{ is unchanged},\\
    -4      & B\text{ decreases and }F\text{ decreases},\\
    -1/4    & B\text{ decreases and }F\text{ does not decrease}.
   \end{cases}
\]
Use the same rule for $c$ with $C,P_2$ in place of $B,P_1$.
Since $P_1$ cannot increase unless $B$ increases, $b-1$ has the
required sign whenever $P_1$ changes. The same holds for $c-1$ and
$P_2$, and $d=-1$ handles $D_0$. If $F$ decreases, at least one of
$B,C$ decreases, so $1+b+c\le-1$. Otherwise $1+b+c\ge1/2$.
For a decrease of $A$, reverse the comparison and negate the witness.

If $A$ is unchanged, set $a=0$. Then $D_0$ is unchanged. Give $b,c$
the signs of the changes of $B,C$, with zero for a tie and magnitude
one otherwise. These signs suffice for the two links. If $b,c$ have
opposite signs and $F$ changes, double the magnitude of the one with
the sign of that change. In all other cases monotonicity already
gives the required sign of $b+c$ whenever $F$ changes.

A strict change on a rounded display has the true sign. At zero
perturbation every required strict sign among $d,b+d,c+d$ has
margin at least $1/2$. Since $|b+c|\le8$, restoring $\varepsilon$
changes each of these forms by at most $1/4$ and leaves the others
unchanged. All forms are now positive at $(\varepsilon,1,1)$ and
have rank three. Negating witnesses converts depths to lengths.
For these integer depths use the exact lengths $2^{-j}$ on each axis of depth
$j$. Every dyadic cell of the tested shape is a translate up to null boundaries. Thus
the assumed case of $\mathrm S$ gives the needed section estimate. Lemma~\ref{lem:pre-section} now proves
weak $\Phi_3$ and Theorem~\ref{thm:reduction} concludes.
\end{proof}

The four normalized points for $a,b,d,c$ form a quadrilateral in this order, since
$a+d=\varepsilon(b+c)$. Two further points lie on the sides joining $d$ to $b,c$, and
the point for $a+b+c$ lies inside the triangle with vertices from $a,b,c$. More
precisely it lies on the diagonal from $a$ to $d$, since
$a+b+c=(1+1/\varepsilon)a+d/\varepsilon$. Thus the remaining test uses one interior
point and two extra boundary points.

\subsection{The exact equivalence}
We connect the monotone model of Theorem~\ref{thm:reduction} with the tetrahedral
configuration of Proposition~\ref{prop:8sign}. For the converse, each of the four
vertex columns must distinguish the rows on its own. Recall that
$C_p(\Lambda)$ denotes the best constant in \eqref{eq:weak}.

\begin{theorem}[The eight-side equivalence]\label{thm:eight-equivalence}
The following five assertions are equivalent.
\begin{enumerate}
\item \textbf{Monotone supports.} The conjecture $\mathrm Z_{\leq 4}$
holds. For every $n$ there is a constant $C_n$ such that
$C_{R(H)-1}(\Lambda_H(\varphi))\leq C_n$ for every $h$, every support
list with $R(H)\leq 4$ and every admissible choice of the monotone maps.

\item \textbf{One monotone family.} Let $K$ be the supremum of $C_3$
over the families
\begin{equation}\label{eq:eight-supports}
 \big\{(A,B,C,D,F(A,B,C),P(A,D),Q(B,D),S(C,D)): A,B,C,D>0\big\}
\end{equation}
with arbitrary positive coordinatewise nondecreasing functions $F,P,Q,S$.
Then $K<\infty$.

\item \textbf{One restricted pairwise-sign test.} Let $K_{\mathrm{tet}}$
be the supremum of $C_3$ over all finite lists of positive eight-tuples
such that each of columns $1,2,3,4$ separately has no ties between
distinct rows. Require that for each ordered pair of rows $y,y'$ there
exist $a,b,c,d\in\R$, allowed to depend on the pair, such that
\[
 t=(a,b,c,d,a+b+c,a+d,b+d,c+d),\qquad
 (y_i'-y_i)t_i>0\quad\text{if }y_i'\ne y_i .
\]
Then $K_{\mathrm{tet}}<\infty$. This is the rank-four $\mathrm S$ test at
the four vertices of a tetrahedron, the barycentre of the face $ABC$
and the midpoints of $AD,BD,CD$, subject to the vertex restriction.

\item \textbf{Positive polynomials.} Restrict each of $F,P,Q,S$ in
(ii) to a sum of at most $N$ monomials with positive coefficients
and nonnegative integer exponents in its allowed arguments.
Let $B(N)$ be the supremum of $C_3$ over these polynomial systems.
Then $\sup_{N\geq 1} B(N)<\infty$.

\item \textbf{Maxima of monomials.} Replace each sum in (iv) by the
maximum of its terms and denote the corresponding supremum by
$B_{\max}(N)$. Then $\sup_{N\geq 1}B_{\max}(N)<\infty$.
\end{enumerate}
Both tests in (iv) and (v) use the full positive orthant, with no bound
on the degrees. One constant must cover all term counts, coefficients,
exponents, inputs and levels. Moreover, $K=K_{\mathrm{tet}}$ even if
(iii) is further restricted to rational entries and no ties in any
column. In particular,
\begin{equation}\label{eq:eight-equivalence}
\begin{aligned}
 \mathrm Z_{\leq 4}
 &\iff K=K_{\mathrm{tet}}<\infty\\
 &\iff \sup_{N\geq 1} B(N)<\infty
 \iff \sup_{N\geq 1} B_{\max}(N)<\infty .
\end{aligned}
\end{equation}
\end{theorem}

\begin{proof}
\emph{(i) and (ii).}
The support list in \eqref{eq:eight-supports} has permutation dimension four by the
signed-group calculation in Theorem~\ref{thm:reduction}. That theorem gives both
directions, including the smaller exponents for $R(H)<4$.

\smallskip\noindent
\emph{(ii) and (iii), with exact constants.}
For a list in (iii), read the first four columns as arguments. If the
argument tuples for an output are weakly ordered on two distinct rows,
then every argument of its support increases strictly in the forward
order. The sum of the corresponding vertex values of the witness is
positive, so the output cannot decrease. Thus each sampled function
is isotone on its support. Extend it by taking the maximum over
preceding sampled tuples and a fixed positive default smaller than all
sample values. All rows now belong to a single family \eqref{eq:eight-supports}, giving
$K_{\mathrm{tet}}\leq K$.

For the reverse, take finitely many boxes with means of $|f|$ strictly
above $\lambda$ in (ii) and one row per distinct sampled site. For
small $\delta>0$, replace each display value $t$ by a rational number
in $(t,(1+\delta)t)$, preserving every strict order and breaking ties
separately in each column. A newly ordered pair of support tuples
was weakly ordered before the change, since no strict inequality
was reversed. The old output is therefore nondecreasing along the
new support order. More explicitly, if a new tuple on row $u$
is below one on row $v$, an old argument strictly larger at $u$
would contradict the preservation of all strict comparisons.
Within each old output level,
order its tied rows by a linear extension of the new support order.
Such an extension is obtained by repeatedly removing a minimal row.
Assign distinct rational output values in the same relative intervals,
again preserving every strict inequality. The resulting table is
monotone. Proposition~\ref{prop:8sign} supplies the signs required in (iii).

Enlarge each witness about its centre using the new lengths. The
volume ratio is at most $(1+\delta)^8$. Choose $\delta$ so small
that every original mean exceeds $(1+\delta)^8\lambda$. All enlarged
boxes are still successful at the same height and cover the old
union. The bound for rational tables thus applies with its original
constant. The strict level set is open and each compact subset has
a finite witness cover. Exhaustion gives $K\leq K_{\mathrm{tet}}$
even under the stronger restrictions.

\smallskip\noindent
\emph{(ii), (iv) and (v).}
Monotonicity gives $B(N),B_{\max}(N)\leq K$. Conversely, on a finite
sample of $m$ rows the construction in Theorem~\ref{thm:positive-polynomials} preserves all
strict orders with arbitrarily large logarithmic gaps, keeps the
four displays as identities on the new sites and uses at most $m$
terms per output. This works
also for maxima. Indeed, replacing the sum in
\eqref{eq:positive-interpolation} by the largest term leaves the
lower bound from $a=b$ intact and removes the error
$L^{-m}\log_2 m$ from the normalized upper bound. Thus under
either (iv) or (v), restriction to the sample followed by
Lemma~\ref{lem:order-stretch} gives the original estimate with a
fixed numerical loss. Exhausting by finite witnesses gives
\[
 \sup_N\max\{B(N),B_{\max}(N)\}
 \leq K\lesssim \min\big\{\sup_N B(N),\sup_N B_{\max}(N)\big\}.
\]
This completes the proof of the equivalence and of Theorem~\ref{main:D}.
\end{proof}

\paragraph{Scope of the equivalence.}
Allowing ties in all four vertex columns gives the larger sufficient
test of Proposition~\ref{prop:8sign}. Independently, the seven-point planar
configuration \eqref{eq:planar-forms} suffices at power two by Proposition~\ref{prop:planar}, whose
section argument adds one logarithm. Consequently
\[
 \mathrm S\ \Longrightarrow\ \mathrm Z_{\leq 4},
 \qquad
 \sup_N B_{\max}(N)=\infty\ \Longrightarrow\
       \neg\mathrm S\ \text{and}\ \neg\mathrm Z.
\]
Indeed divergence contradicts both specified instances of $\mathrm S$.
Finiteness proves (i) and (iii). The equivalence leaves open the reverse implications to the two
unrestricted configurations and the case $R(H)>4$.

\paragraph{Finite sums of products.}
Uniformity on finite positive sums of products suffices for \eqref{eq:weak}
provided the bound is independent of the number of summands. Work
with the original Euclidean lengths. For a bounded nonnegative input
on a box containing finitely many strict witnesses, take its averages
on successively finer rectangular partitions, extended by zero outside.
These approximants are finite nonnegative sums of products of interval
indicators. They converge in $L^1$ by density of continuous functions
and contractivity, so all finitely many strict averages survive.
Jensen's inequality controls the modular by the original one.
Exhaustion and monotone truncation conclude. The converse is restriction.

\subsection{One analytic test at every scale}

\begin{corollary}[Local form of the eight-side question]\label{cor:local}
There is a fixed quadruple of bounded real-analytic functions in
\eqref{eq:eight-supports} whose best weak $\Phi_3$ constant at every
positive diameter cutoff equals $K$. Finiteness at one cutoff is
equivalent to the five assertions of Theorem~\ref{thm:eight-equivalence}.
For this quadruple, every $f\in L^1(G)\setminus L(\log L)^3(G)$,
$G=(0,1)^8$, admits a rearrangement of $|f|$ with infinite upper
averages at every point of $G$.
\end{corollary}
\begin{proof}
Apply Theorem~\ref{main:A} with the first four sides designated as displays.
Its supremum equals $K$ since the resulting system itself has these
displays. Use Theorem~\ref{thm:eight-equivalence} for the equivalence.
The support list has $R(H)=4$, so the last assertion follows from
Theorem~\ref{main:B}(i) independently of the finiteness of $K$.
\end{proof}

\subsection{A comparison formulation for every support list}

The following restatement of $\mathrm Z$ puts the two conjectures
in the same language, including when parameters are hidden.

\begin{proposition}[A finite choice of comparison points]\label{prop:comparison}
Fix $H=(S_i)_{i=1}^n$. In a simplex with vertices $v_1,\ldots,v_h$,
fix for each $i$ and $j\in S_i$ the point
\[
 b_{ij}=\frac23 v_j+\frac{1}{3|S_i|}\sum_{u\in S_i}v_u.
\]
A finite table of positive side vectors $y^a$ is a sample of a system
on $H$ if and only if the rows admit $h$ auxiliary weak orders (total
orders allowing ties), represented by positive integer ranks $x_v^a$,
with the following property. For each pair of rows $a,b$ take the
unique affine function on the simplex with
\[
 L_{ab}(v_j)=\sgn(x_j^b-x_j^a),\qquad \sgn(0)=0.
\]
Then for each $i$ with $y_i^a\ne y_i^b$ one must have
\[
 \exists\, j\in S_i\qquad (y_i^b-y_i^a)L_{ab}(b_{ij})>0.
\]
This formulation allows arbitrary singleton maps. For an identity
display, at most one per parameter, require in addition that its length
column induce exactly the designated auxiliary order, ties included.
Consequently $\mathrm Z$ is equivalent to bounding $C_{R(H)-1}$ by
$C_n$ on all these finite tables, with no auxiliary coordinate appended
to the rectangles.
\end{proposition}

\begin{proof}
If an output increases strictly, some supported argument increases
strictly. Its weight at the corresponding point exceeds one half,
giving the required sign. Reverse the pair for decreases. Conversely,
a positive evaluation requires a positive vertex value on the support.
Thus whenever the argument tuple increases weakly the output cannot
decrease. In particular equal tuples have equal values, so the finite
assignment is single-valued and extends by preceding maxima. For
displays use the displayed lengths themselves in place of their
ranks. Finite witness exhaustion proves the constant assertion.
\end{proof}

In $\mathrm S$ one point per measured side is fixed for all comparisons
and the affine function varies. In this description of $\mathrm Z$,
the auxiliary orders are fixed for the whole table. They determine
the affine function for each pair, but the point for side $i$ can be
chosen anew from its $|S_i|$ candidates. Here tied auxiliary arguments
require zero evaluations. In $\mathrm S$ tied side lengths impose no
restriction. The power in $\mathrm Z$ is computed from $H$, even if
$R(H)\ne h$.

\subsection{When the equivalence extends to other supports}

For any class of families let its cost at $p$ be the supremum of
$C_p$ over the class, possibly infinite.

\paragraph{Conventions on displays.}
By Theorem~\ref{main:A} we may prescribe one singleton output per displayed parameter
to be the identity without changing the cost. The resulting subclass already
contains a system attaining the unrestricted cost at every positive cutoff.

\begin{proposition}[A criterion for resolving ties]\label{prop:ties}
Consider a finite table with $h$ displays and further columns $Y_e$
having prescribed nonempty supports $J_e\subseteq[h]$. For every
$Y_e(u)<Y_e(v)$ with no strictly increasing argument in $J_e$ from
$u$ to $v$, choose a tied argument $j\in J_e$ and draw $u\to v$
in the block of equal values of that argument. A missing choice
counts as failure.

An order refinement to a monotone table with all displays injective
exists exactly when the choices can be made with no directed cycle
in any block. Every original strict comparison must be preserved.
The refined lengths can be chosen arbitrarily close from above and
all output ties can be split as well.
\end{proposition}

\begin{proof}
In a refinement a strict output increase requires at least one
increasing argument, which gives the choices. All arrows then follow
strict orders. Conversely, order each block by repeatedly removing a
vertex with no incoming arrow, which exists in a nonempty finite
acyclic graph. Refine the displays accordingly. Every strict output
increase now has an increasing argument. Thus a decrease along an
increasing tuple is impossible. Since the refined displays are injective
and the supports are nonempty, no two distinct rows have identical
tuples on any output support. Split the remaining output ties by
the linear extensions used in Theorem~\ref{thm:eight-equivalence}.
\end{proof}

\begin{theorem}[Displayed supports and a fixed simplex]\label{thm:berge}
Take $h$ identity displays and additional outputs on nonempty supports
$J_e$. A Berge cycle of length $l\geq 2$ consists of distinct vertices
$v_1,\ldots,v_l$ and distinct output indices $e_1,\ldots,e_l$ with
$v_j,v_{j+1}\in J_{e_j}$ cyclically. The following are equivalent.
\begin{enumerate}[label=(\arabic*)]
\item $R(H)=h$.
\item There is no even Berge cycle.
\item Fix the vertices of an $(h-1)$-simplex for the displays and for
each $e$ choose any point with positive barycentric weights exactly
on $J_e$. Every finite monotone table satisfies the pairwise signs
at these fixed points.
\end{enumerate}
In this case, for every $p\geq 0$ the support cost equals the cost of
the finite $\mathrm S$ test at these points with injective display
columns. It also equals the cost if display ties are allowed subject
to Proposition~\ref{prop:ties}.
\end{theorem}

\begin{proof}
An even cycle allows alternate signs in one group on its $l$ vertices.
All $l$ cycle outputs can be ordered independently because each sees
opposite orders. One cycle display and all $h-l$ other displays can
be prescribed too. This gives $h+1$ universal columns, proving that
(1) implies (2).

Assume (2) and fix an ordered pair of rows. Give each vertex a sign
$\sigma_v$ from its change, choosing arbitrarily at ties. For every
strictly changing output of sign $\tau_e$ select a vertex $v(e)\in J_e$
with actual change of this sign. Monotonicity gives one. For every
$u\in J_e$ of opposite sign draw $u\to e\to v(e)$ in the bipartite
graph of vertices and outputs. A simple directed cycle would have
an even number of outputs since the vertex signs alternate. Its
vertices and output indices would all be distinct within their two
parts, producing an even Berge cycle contrary to (2). Give the vertices integer positions $j(v)$ in a
topological ordering. Prescribe affine values $\sigma_v M^{j(v)}$
at the vertices. For sufficiently large $M$, the selected vertex
outweighs all opposing terms in each positive barycentric combination.
This gives (3).

To prove the converse, fix the points in (3). If $h+1$ columns were
universal, the homogeneous vectors $(1,p_i)$ of their points would
satisfy $\sum_i c_i(1,p_i)=0$ for some coefficients not all zero.
On two rows prescribe the signs of the nonzero $c_i$, filling the
other signs arbitrarily. We can take the displays to be identities
here, since any strict increase of a singleton output forces a strict
increase of its argument. An affine witness $L$ in (3) would then give
$\sum_i c_iL(p_i)>0$, contradicting the dependence. The displays supply $h$ orders. This
proves that (3) implies (1).

When display columns have no ties, every positive barycentric
combination enforces isotonicity on its support, as in Theorem~\ref{thm:eight-equivalence}.
Conversely, refine monotone tables and apply (3). The proof by
concentric enlargement gives equality of costs. The same proof
works for every table admitting the acyclic choices, since its
refinement is monotone.
\end{proof}

For $ABC,AD,BD,CD$ a cycle of length two would repeat a pair and
a cycle of length four would have to use all three links through
$D$, which a simple cycle cannot do. This gives a second proof
of the exact $\mathrm S$ test in Theorem~\ref{thm:eight-equivalence}.

\section{Quantitative estimates for finite sums and maxima}\label{sec:polynomials}
In Theorem~\ref{thm:eight-equivalence} the number of terms is
unrestricted. We now fix $N$ and study the growth of $B(N)$ and
$B_{\max}(N)$. The key observation is that it suffices to count
exponents in two of the four dependent sides. Here a positive polynomial
means a nonempty sum of monomials with positive coefficients and
nonnegative integer exponents, unless otherwise specified.
\subsection{A comparison test at a leaf}

Write $L_A=P$, $L_B=Q$, $L_C=S$ for the three links in the eight-side family. A test at
the leaf $A$ involves just the triple $F$ and the link $P$. The other two links need
only be nondecreasing in their arguments.

\begin{theorem}[Transport at a leaf]\label{thm:leaf}
Let all four outputs be positive and coordinatewise nondecreasing. Use true depths
$a=-\log_2 A$, $b=-\log_2 B$, $c=-\log_2 C$, $d=-\log_2 D$ and write
\[
 f_{b,c}(a)=-\log_2 F(2^{-a},2^{-b},2^{-c}),\qquad
 p_d(a)=-\log_2 P(2^{-a},2^{-d}).
\]
Suppose these sections in $a$ are increasing homeomorphisms of $\R$. For each pair of
triples $(b,c,d),(b',c',d')$, suppose the maps
\[
 T_0=\mathrm{id},\qquad T_F=f_{b',c'}^{-1}\circ f_{b,c},\qquad
 T_P=p_{d'}^{-1}\circ p_d
\]
are totally ordered under pointwise comparison. For each pair of maps one inequality
must hold throughout the real line. Then the weak $\Phi_3$ estimate holds for arbitrary
inputs with an absolute constant.
\end{theorem}

\begin{proof}
We use Lemma~\ref{lem:add-dimension} with old axes $B,C,D,Q,S$ and final axes $A,F,P$. For a finite test
write $h_0=\mathrm{id}$, $h_F=f_{b,c}$, $h_P=p_d$ at the first sample, and use primes at
the second. We adapt the cut construction of \cite[Lemma~7.2]{mart},
using inverse images under the sections in place of translations.
For the entire finite test, choose on each final axis $j$ a cut for each bit strictly
separating the true depths omitting it from those including it. Rounding is
nondecreasing, so the cuts can be taken nondecreasing along the axis, with exterior cuts
for constant membership. At the first sample order the bits by the keys
$h_j^{-1}(\mathrm{cut})$, using a fixed tie rule preserving chain order. The keys below
$a$ give the prescribed prefix. A cut $\kappa$ on axis $j$ has key
$(h'_j)^{-1}(\kappa)=T_j(h_j^{-1}(\kappa))$ at the second sample.
If a bit on $j$ precedes a bit on $l$ and follows it at the second
sample, their first keys $t,r$ satisfy $t\leq r$ and $T_j(t)\geq T_l(r)$,
with at least one inequality strict by the common tie rule. Since $T_l$ is
strictly increasing, $T_j(t)>T_l(t)$. Hence $T_j\ge T_l$ throughout
$\R$ and $T_j\ne T_l$ by the pointwise order assumption.

Use variables $u,v,w$ and the old and final forms, respectively,
\[
 (u,v,w,u+w,v+w),\qquad (0,u+v,w).
\]
It suffices to realize the strict old signs and give the final forms the reverse order
of the maps, imposing no condition between identical maps. Write $\Delta$ for second
minus first. If $\Delta d>0$, put $w=1$, so $T_P\leq T_0$. For $\Delta b<0$ choose $u<0$
with $u+1$ of the required sign for the depth change of $Q$, if strict. For $\Delta b=0$
put $u=0$. For $\Delta b>0$ any $u>0$ works by monotonicity. Make the same choices for
$v$ using $c,S$.

If $T_F\geq T_0$ and $T_F\ne T_0$, at least one of $b,c$ decreases by monotonicity.
Taking any positive choices small gives $u+v<0$. If $T_F=T_0$, the same small choices
give $u+v<1$, which suffices. If $T_F\leq T_0$ and $T_F\ne T_0$, at least one of $b,c$
increases. The free positive choices can make $u+v$ any positive number.
Choose $0<u+v<1$ if $T_F\ge T_P$ and the maps differ, or $u+v>1$ if
$T_F\le T_P$ and they differ. If $T_F=T_P\ne T_0$ take $u+v=1$.
Identical maps impose no strict inversion constraint. These choices realize every required inequality.

If $\Delta d=0$, take $w=0$. The link signs follow from the signs of $\Delta b,\Delta
c$, so one can choose $u,v$ with those signs and give their sum the required sign by the
same monotonicity argument. Here $T_P=T_0$. For $\Delta d<0$ reverse the samples and
negate the witness, since inversion reverses the pointwise order of increasing
homeomorphisms. Thus the same words and old forms work for every pair, with witnesses
chosen separately. This proves both hypotheses of the lemma.
\end{proof}

\subsection{Two counts of exponents suffice}

\begin{corollary}[Median envelopes]\label{cor:median}
For a positive polynomial $H$ let $m_X(H)$ count the distinct exponents of $X$ in $H$,
including zero when present. For the eight-side family the weak $\Phi_3$ constant is at
most
\[
 C\min_{X\in\{A,B,C\}}m_X(F)\,m_X(L_X).
\]
In particular $B(N)\leq CN^2$. At a fixed leaf $X$ the bound also holds for sums of the
indicated numbers of powers of $X$ with nonnegative real exponents and arbitrary
positive nondecreasing coefficient functions of the remaining arguments. The two links
away from $X$ may be arbitrary positive nondecreasing functions.
\end{corollary}

\begin{proof}
Take $X=A$. For $F=A^\alpha U(B,C)$ and $P=A^\beta V(D)$ with $\alpha,\beta>0$, the
transports are translations. Hence Theorem~\ref{thm:leaf} applies. A zero exponent is allowed by a
finite test argument. On the finite list of $A$ values replace each such factor $1$ by
$(A/A_{\min})^\epsilon$ with $\epsilon>0$ small enough that this lies in $[1,2]$.
Enlarging the corresponding sides about the center of each box costs at most a factor
four in volume. Thus the bound at threshold $\lambda/4$ for the modified family
suffices. Finite tests suffice since for locally integrable inputs open witness boxes
cover the superlevel set and admit a countable subcover. A finite right side implies
local integrability.

Group like powers and write
\[
 F(A,B,C)=\sum_{r\in I} A^r g_r(B,C),\qquad
 U_r(B,C)=\inf_{t>0}t^{-r} F(t,B,C).
\]
Each $U_r$ is finite, nondecreasing in both arguments and at least $g_r>0$. We claim
\[
 \tfrac12 F(A,B,C)\leq\max_{r\in I}A^r U_r(B,C)\leq F(A,B,C).
\]
The upper bound follows by taking $t=A$. For the lower bound choose a median $r$ of the
exponents with weights $A^s g_s(B,C)$, $s\in I$. In
\[
 (A/t)^rF(t,B,C)=\sum_{s\in I}(t/A)^{s-r} A^s g_s(B,C)
\]
the terms with $s\geq r$ retain at least half the total original mass when $t\geq A$.
Those with $s\leq r$ do so when $t\leq A$. Taking the infimum proves the claim.

Use the same construction for $P$, obtaining $V_s(D)$. Every witness box is contained in
a concentric box with $F,P$ replaced by $2A^rU_r,2A^sV_s$ for some pair $r,s$, at volume
cost at most four. Apply the single-power bound at $\lambda/4$ and sum over pairs.
Doubling of $\Phi_3$ and permutation of the leaves give the conclusion.
\end{proof}

\subsection{A limit of approximation by fixed powers}

A record chooses a leaf $X$ and two fixed real exponents $\alpha,\beta$. It approximates
$F,L_X$ in base-two logarithms by $\alpha\log_2 X+u$ and $\beta\log_2 X+v$, where the
intercepts may be arbitrary functions of all parameters except $X$. A record covers a
tuple when both absolute errors are at most $K$.

\begin{proposition}\label{prop:power}
For every $K\geq 0$ and every positive integer $N$, there are polynomials with $N$ terms
per output and a finite test requiring at least $N^2$ records, even if different records
use different leaves.
\end{proposition}

\begin{proof}
Let $M=N^2+1$, take $L>32M(K+1)$ and put
\[
 H(t)=\sum_{r=1}^N2^{-Lr^2}t^r,\qquad
 F=H(ABC),\qquad L_X=H(XD)\quad (X=A,B,C).
\]
For $1\leq i,j\leq N$ take the cube in the four base-two logarithms of the parameters with center
\[
 (2Li/3,\,2Li/3,\,2Li/3,\,2Lj-2Li/3)
\]
and radius $L/8$ in the maximum norm. In each cube take the product of $M$ equally
spaced points per axis including the endpoints. Whenever $|\log_2 t-2Li|\leq 3L/8$, the
ratio of term $i+m$ to term $i$ for $m\ne 0$ is at most $2^{-Lm^2/2}$. The sum of these
bounds is less than one. Thus $\log_2 H(t)$ differs from $-Li^2+i\log_2 t$ by at most
one. Throughout the cube this applies to $ABC$ with index $i$ and to every $XD$ with
index $j$.

If a record has $|\alpha-i|\geq 1/3$ or $|\beta-j|\geq 1/3$, then on each line parallel
to its chosen leaf the covered points lie in an interval of length at most $6(K+1)$ in
that logarithm. Indeed one affine discrepancy of slope at least $1/3$ in absolute value
must have magnitude at most $K+1$. The grid spacing exceeds this length, so the record
covers at most $M^3$ of the $M^4$ points. With fewer than $N^2$ records, each cube would
therefore need a record with both slope errors strictly below $1/3$. Such a record can
serve in this way for only one pair $(i,j)$, a contradiction.
\end{proof}

This obstruction concerns the number of fixed-power approximations. In fact $H$ here is
an increasing homeomorphism of the positive half-line. Its common outer action cancels
in the transports of Theorem~\ref{thm:leaf}, leaving translations. These very families therefore
satisfy the desired maximal estimate uniformly in $N$.

\subsection{Replacing sums by maxima without a loss in term count}

Recall that $B_{\max}(N)$ refers to maxima with the same term
limit as the sums defining $B(N)$. The next comparison preserves $N$.
\begin{theorem}[Two equivalent estimates at each fixed count]\label{thm:summax}
For every $N\geq 1$,
\[
 C^{-1}B_{\max}(N)\leq B(N)\leq C B_{\max}(N),
\]
with an absolute $C$. More generally, fix the number of parameters, the displayed
axes and the allowed supports on the full positive orthant. At any power $p\ge0$,
the suprema of $C_p$ over sums and over maxima with at most $N$ terms
per nondisplay side are comparable, with constants depending only on the
dimensions and $p$. Both suprema allow all coefficients and exponents
in the indicated classes.
\end{theorem}

\begin{proof}
For a sum $T=\sum_\nu m_\nu$ introduce positive variables $s_\nu$ with product measure
$d\mu(s)=\prod_\nu e^{-s_\nu}\,ds_\nu$, using the same $s$ for the entire family. At
each parameter site,
\[
 \mu\Big\{s:\max_\nu m_\nu/s_\nu\leq t\Big\}
 =\prod_\nu\int_{m_\nu/t}^{\infty}e^{-u}\,du
 =\exp(-T/t),\qquad t>0 .
\]
Thus the maximum lies in $[T,2T]$ on a set of measure $\rho=e^{-1/2}-e^{-1}$. Use
disjoint sets of variables and the product measure for the $a$ outputs. Take a finite
collection of strictly successful rectangles and fix one parameter site
for each before varying $s$. Partition the union by the first witness. The integral in $s$ of the total measure of pieces
whose witness has all $a$ good comparisons is $\rho^a$ times the original measure. Every
such piece lies in the corresponding level set at height $2^{-a}\lambda$ by concentric
enclosure. For each $s$, the union of the pieces satisfying all the comparisons
is thus bounded in measure by the maximal inequality for the corresponding
maxima. The measure of that union is a finite sum of measurable functions
of $s$. Integrate this bound, use $\Phi_p(ct)\leq c(1+\log c)^p\Phi_p(t)$
for $c\geq 1$, then exhaust by finite collections. This proves the upper bound for $B$.

Conversely take a finite table for maxima, replace each parameter $x_j$ by $x_j^q$ and
each coefficient $c$ by $c^q$ for one large integer $q$, leaving all exponents
unchanged. The new sum $T_q$ and the old maximum $U$ satisfy
\[
 q\log_2 U\leq\log_2 T_q\leq q\log_2 U+\log_2 N .
\]
The displayed logs scale by $q$. Every strict order is preserved with arbitrarily large
gaps. Ties can split. Lemma~\ref{lem:order-stretch} transfers the estimate back to the maxima. In particular
no $q$th root of a polynomial is needed.
\end{proof}

\begin{corollary}[A restricted coefficient test]\label{cor:coeff}
The same equivalence, with dimensional constants at the indicated power, holds if every
coefficient in the maximum test is required to be an integral power of two and every
exponent in an allowed argument is a strictly positive integer. One can in addition restrict to
finite samples on which the winning monomial at each site dominates every other term by
an arbitrarily prescribed finite factor.
\end{corollary}

\begin{proof}
On a finite test first remove duplicate terms. Perturb the coefficient logs by
arbitrarily small amounts outside the finitely many hyperplanes of ties at sampled
sites, preserving every strict output comparison. Multiply every term of an output by
the same product of its allowed variables, each to a sufficiently small positive
rational power. This preserves the winners and all strict comparisons on the sample. Let
$L$ clear the denominators. Use the new sites $x_j^q$, multiply the perturbed exponents
by $L$, and multiply each base-two log-coefficient by $qL$ before rounding to the
nearest integer. Then each term log equals $qL$ times its perturbed value up to $1/2$,
while display logs scale by $q$. Let $q$ grow. All required gaps follow and Lemma~\ref{lem:order-stretch}
applies.
\end{proof}

An equivalent finite formulation therefore uses integer slopes and offsets in the
maximum of affine functions of the log parameters, with unique winners on the sample. It
still allows arbitrarily many changes of winner across the rows. The averaging argument
in Theorem~\ref{thm:summax} works one witness at a time. No simultaneous comparison for all rows is
required.

\subsection{Arbitrarily many crossings with a uniform bound}

\begin{proposition}\label{prop:many-crossings}
At a fixed leaf $A$, suppose $F$ is a sum of $u$ terms $H_i(A^{\alpha_i}U_i(B,C))$ and
$P$ a sum of $v$ terms $K_j(A^{\beta_j}V_j(D))$. The exponents are positive, $U_i,V_j$
are positive and nondecreasing, and $H_i,K_j$ are increasing homeomorphisms of
$(0,\infty)$ onto itself. Then the weak $\Phi_3$ constant is at most $Cuv$, without
restrictions on $Q,S$ beyond positivity and monotonicity. There are positive polynomial
examples with $N$ terms per output and an absolute bound for which, at each leaf, a pair
of transports changes relative order at least $N-1$ times.
\end{proposition}

\begin{proof}
First take one term on each axis. The outer homeomorphisms cancel in the transports,
leaving translations, so Theorem~\ref{thm:leaf} applies. Multiplication of a term by a positive
constant preserves this property. To handle the sums, use the product measure of
Theorem~\ref{thm:summax}, now just on $F,P$. Both maxima enclose their sums within factor two on a
set of measure $\rho^2$ at each witness. For each fixed set of weights there are at most
$uv$ possible pairs of winning terms, so summing over these pairs and integrating gives
$Cuv$.

For $N=1$ the crossing requirement is empty and single monomials suffice.
For $N\geq 2$ put $L=4N+4$ and define
\[
 J(t)=\sum_{r=1}^N 2^{-Lr^2}t^r,\quad F=J(ABC),\quad
 L_X=\sum_{r=1}^N 2^{-Lr^2}(XD^{e_r})^r,\quad
 e_r=\begin{cases}1&r\text{ odd},\\2&r\text{ even}.\end{cases}
\]
The odd and even subsums give two outer homeomorphisms, so $u=1,v=2$ suffice at any
leaf. At $A$ compare $(B,C,D)=(1,1,1)$ with $(2^{-3/2},1,1/2)$. The triple transport in
true depth sends $a$ to $a-3/2$. Compare the old link at $A$ with the new link at
$2^{3/2}A$. At $A=2^{2Li}$ the old term of index $i$ is $2^{Li^2}$, and every other old
term divided by it is $2^{-L(r-i)^2}$. The new term of index $r$ is the old one
multiplied by $2^{(3/2-e_r)r}$. The sum of absolute changes off index $i$, relative to
the old leading term, is at most
\[
 (1+2^{N/2})\sum_{m\ne 0}2^{-Lm^2}<1/4.
\]
At index $i$ the relative change is at least $\sqrt{2}-1$ for odd $i$ and at most $-1/2$
for even $i$. Hence the sign alternates. Strict monotonicity of the new link converts
these differences into alternating order between the two transports, and continuity
supplies the crossings. Permuting the leaves proves the assertion.
\end{proof}

Thus even the number of crossings at every leaf can grow without forcing growth of the
maximal constant. The proof groups powers by a common inner monomial before averaging.
The bound is independent of the degrees of the outer polynomials.

\subsection{Restrictions on a possible counterexample}
By Corollary~\ref{cor:median} all three products of exponent counts must tend to
infinity along any sequence of polynomial systems whose weak constants
tend to infinity. If such a sequence exists, one can find another with
strictly positive exponents in every allowed argument. Indeed,
Theorem~\ref{thm:summax} and Corollary~\ref{cor:coeff} first reduce unboundedness to maxima
with these exponents. To return to sums, at each site $x$ of a finite
test replace the parameters by $x^q$ componentwise and each maximum of
$c_\nu x^{\alpha_\nu}$ by the polynomial
$\sum_\nu c_\nu^q X^{\alpha_\nu}$ evaluated at $X=x^q$.
The logarithm of that sum differs from $q$ times the logarithm of
the maximum by at most $\log N$. Letting $q$ grow, Lemma~\ref{lem:order-stretch} transfers
a hypothetical uniform estimate for the positive-exponent sums back
to these maxima. This argument preserves the number of terms.

For such positive-exponent sums the sections at each leaf are increasing
homeomorphisms in true depth. By Theorem~\ref{thm:leaf},
for each sufficiently large member of the sequence and at each leaf,
there must be two parameter triples for which two of the three
transports cross. One must be the triple transport, since the identity
and the link transport are always comparable. Proposition~\ref{prop:power} shows
why the number of fixed-power approximations alone cannot certify
divergence. For the finite maximum test Corollary~\ref{cor:coeff} allows dyadic
coefficients, strictly positive integer exponents and arbitrarily
separated winners.

For the eight-dimensional model it remains to decide whether
\[
 \sup_{N\ge1} B_{\max}(N)<\infty .
\]
By Theorem~\ref{thm:eight-equivalence} and Corollary~\ref{cor:local},
a positive answer would settle $\bZ_{\le4}$. A negative answer would
give one fixed analytic family in eight dimensions for which $W_3$
fails at every diameter cutoff.

\clearpage
\pdfbookmark[1]{Use of artificial intelligence}{ai-use}
\section*{Use of artificial intelligence}
During the preparation of this manuscript, the authors used AI to assist with mathematical computations, checking of parts of the proofs, and language editing. The authors take full responsibility for the mathematical arguments and the final content of the manuscript.

\pdfbookmark[1]{References}{refs}

\clearpage

\section*{Acknowledgments}
J. Chen, D. Fan, and J. Zhao are partially supported by the National Key R\&D Program of China under Grant No. 2022YFA1005703. Additional support is provided by the National Natural Science Foundation of China under Grant No. 12571109 (J. Chen, D. Fan and J. Zhao) and Grant No. 12371105 (D. Fan).

\bigskip

\noindent Jiecheng Chen, School of Mathematical Sciences, Zhejiang Normal University, Jinhua 321004, China\\
Email address: \href{mailto:jcchen@zjnu.edu.cn}{\texttt{jcchen@zjnu.edu.cn}}.
\par\medskip

\noindent Dashan Fan, Department of Mathematical Sciences, University of Wisconsin--Milwaukee, Milwaukee, WI 53211, USA.\\
Email address: \href{mailto:fan@uwm.edu}{\texttt{fan@uwm.edu}}.
\par\medskip

\noindent Fengyou Sun, School of Computer Science and Technology, Zhejiang Normal University, Jinhua 321004, China\\
Email address: \href{mailto:fengyou.sun@zjnu.edu.cn}{\texttt{fengyou.sun@zjnu.edu.cn}}.
\par\medskip

\noindent Junyan Zhao, School of Mathematical Sciences, Zhejiang Normal University, Jinhua 321004, China\\
Email address: \href{mailto:jyzhaomath@zjnu.edu.cn}{\texttt{jyzhaomath@zjnu.edu.cn}}.
\par

\end{document}